%% file: main.tex
\documentclass[11pt,a4paper]{article}

\def\CleanRevision{1}

\usepackage[margin=2.5cm]{geometry}
\usepackage{xcolor}
\usepackage{amsmath,amssymb,amsthm}
\usepackage{graphicx}
\usepackage{enumitem}
\usepackage[authoryear,round]{natbib}
\usepackage{hyperref}

\graphicspath{{./figs/}}

\newif\ifmarkrevisions
\ifdefined\CleanRevision
  \markrevisionsfalse
\else
  \markrevisionstrue
\fi
\newcommand{\rev}[1]{\ifmarkrevisions\textcolor{red}{#1}\else#1\fi}
\newenvironment{revblock}
  {\begingroup\ifmarkrevisions\color{red}\fi}
  {\endgroup}

\theoremstyle{plain}
\newtheorem{theorem}{Theorem}
\newtheorem{proposition}{Proposition}
\newtheorem{corollary}{Corollary}
\theoremstyle{definition}
\newtheorem{definition}{Definition}
\newtheorem{assumption}{Assumption}
\theoremstyle{remark}
\newtheorem{remark}{Remark}

\newcommand{\excl}[1]{{\backslash \hspace{-0.45em} #1}}
\title{Information Flow within Infinite-Dimensional Systems}
\author{
  Kewei Huang\textsuperscript{1}
  \and
  X. San Liang\textsuperscript{1,2,3}\thanks{Corresponding author: \href{mailto:xsliang@fudan.edu.cn}{xsliang@fudan.edu.cn}.}
}
\date{}

\begin{document}

\maketitle

\begin{center}
  \textsuperscript{1}School of Data Science, Fudan University, Shanghai, China\\[0.5em]
  \textsuperscript{2}Department of Atmospheric and Oceanic Sciences, Fudan University, Shanghai, China\\[0.5em]
  \textsuperscript{3}Department of Artificial Intelligence, Southern Marine Science and Engineering Guangdong Laboratory (Zhuhai), Zhuhai, China
\end{center}

\begin{abstract}
The past decades have seen wide applications of the Liang-Kleeman information flow, a theory of information flow rigorously established from first principles. The original formalism, however, is with respect to finite dimensional systems. This study systematically generalizes it to infinite-dimensional Hilbert spaces by overcoming obstacles such as the lack of canonical Lebesgue measure, and a suitable representation of the key machinery, namely, freeze operator as introduced by Liang (2016). The new formalism is built with the aid of Fomin's differentiability and Bogachev's theory of measure transport, with which the local density transport and freeze operation are henceforth established. The resulting information flow is represented as a contraction between the original conditional source measure and the adjoint variation of the complement measure, which is induced by a freeze operation. An important property is its independence of reference measure, implying that it should be intrinsic in nature. For linear additive-noise systems, this reduces to a trace formula involving drift and covariance sub-blocks.

The theory has been employed to study squall lines, one type of the most destructive weather systems. A straightforward application to a dataset reveals a bipartite subnetwork that has not been reported before: \rev{at the forefront, a bidirectional mesoscale--convective feedback with opposing information transfer effects accompanies the emergence and rapid development of the squall line; at the rear, this opposite-sign feedback pattern disappears as the squall line decays.} This new finding out of information flow diagnostics is expected to help build numerical models for the forecasting of this weather hazard.
\end{abstract}


\input{sections/introduction}

\input{sections/preliminaries}
\input{sections/main1}
\input{sections/main2}
\input{sections/main3}
\input{sections/exp}

\input{sections/conclusions}
\input{sections/symbols}

\bibliographystyle{plainnat}
\bibliography{reference}

\end{document}

%% file: sections/introduction.tex
\section{Introduction}

Information flow, or information transfer as may be referred to in the literature, has been rigorously established during the past decades (cf. \cite{Liang2016} and the references therein). Apart from its transparent interpretation in physics, what makes it particularly riveting is that it provides a natural measure for causality\cite{Liang2014}, and hence an approach of causal inference distinctly different from the existing ones such as \cite{granger},  \cite{Pearl2000},\cite{Schreiber2000}, \cite{Rubin}, etc. For this reason, among others, it has been widely applied in the diverse disciplines such as climate science \cite{if_apply1,if_apply6}, neuroscience
\cite{if_apply3}, financial economics\cite{if_apply5}, quantum mechanics\cite{Ghosh2025}, to name several.

The formalism thus far, however, is with respect to finite-dimensional systems or vector fields.  One naturally wants to extend it to an infinite dimensional  setting and works with partial differential equations (PDEs).
Indeed, in reality, many systems are infinite-dimensional: atmospheric flows are governed by Navier-Stokes equations, neural population activity can be represented by brain wave equations; climate change is usually organized into a sequence of modes, and so on and so forth. It is therefore imperative to generalize the formalism in Liang (2016)\cite{Liang2016} to infinite dimensional systems.

The generalization, however, is not an easy task; it is faced with several obstacles. The principal analytical obstacle is the absence of a locally finite,
translation-invariant Lebesgue measure on an infinite-dimensional Hilbert
space \cite{Bogachev1998}, while
densities and entropies must be defined relative to a suitable reference measure. Second, as a measure evolves,
   we must prove that it remains absolutely continuous with respect to the reference measure. Third, we need a unified measure-level derivation based on the original system and, following \cite{Liang2016}, the frozen system evolutions, applicable to both deterministic and stochastic systems. It is unclear how the key machinery introduced in \cite{Liang2016}, the freeze operation, should be represented within the new framework.

We aim to overcome these obstacles to formulate the information flow in an infinite-dimensional Hilbert space. In the following section,  a brief introduction of the basic concepts and the analytical setting are provided.
Section~\ref{sec:infiniteLiouville} establishes the local density transport, and
Section~\ref{sec:main2} derives the general intrinsic information-flow
formula and its stochastic realization.
As a particular (and important) case, linear systems are examined (Section~\ref{sec:main3}), and a concise formula results in terms of the trace of matrix products.
The theory is then applied to investigating the dynamical processes of a real atmospheric dynamics problem (Section~\ref{sec:experiments}).
This study is summarized in Section~\ref{sec:conclusions}.

%% file: sections/preliminaries.tex
\section{Preliminaries}
\label{sec:preliminaries}

\subsection{Infinite-Dimensional Stochastic Evolution}
\label{subsec:stochastic_evolution}

Throughout the paper, we consider the state in a setting of Hilbert space which is assumed to be real and separable. The
dynamics takes place on a filtered probability space
\((\Omega,\mathcal F,(\mathcal F_t)_{t\in[0,T]},\mathbb P)\) with a fixed
time horizon \(T>0\). Let
\(V\) be the state space of the evolution: \(X_t\) is a
\(V\)-valued random variable. Its inner product and norm are denoted by
\(\langle\cdot,\cdot\rangle_V\) and \(\|\cdot\|_V\), respectively.
Let \(H\) be a Hilbert space continuously and densely embedded in \(V\).
It provides the admissible directions for the differential calculus and
measure-theoretic integration-by-parts arguments on \(V\); write \(j_H:H\to V\) for
the inclusion map. Identifying \(H\) with its dual \(H^*\) via the
Riesz isomorphism, the adjoint inclusion \(j_H^*:V^*\to H\) yields the
Gelfand triple
\begin{equation}
    \label{eq:gelfand_triple}
    V^*\hookrightarrow H\hookrightarrow V.
\end{equation}
All derivatives, generators, and trace operations below are taken along the
directions of \(H\). Its inner product and norm are denoted by
\(\langle\cdot,\cdot\rangle_H\) and \(\|\cdot\|_H\).

The state \(X_t\) evolves according to
\begin{equation}
    \label{eq:spde}
    dX_t=A(X_t)\,dt+B(X_t)\,dW_t,
    \qquad t\in[0,T],
\end{equation}
where \(A:V\to H\) is the drift map and \(B:V\to L_2(H,V)\) is the
diffusion coefficient, with \(L_2(H,V)\) denoting the Hilbert--Schmidt
operators from \(H\) to \(V\). Here \(W\) is a cylindrical Wiener process
on \(H\). The Hilbert--Schmidt property of \(B\) ensures that the stochastic
integral is well-defined as a \(V\)-valued process.

The state space \(V\) carries no Lebesgue-type reference measure: an
infinite-dimensional Hilbert space admits no locally finite,
translation-invariant Borel measure \cite{Bogachev1998} . We therefore equip \(V\) with its
Borel \(\sigma\)-algebra \(\mathcal{B}(V)\) and work with the space
\(\mathcal{P}(V)\) of Borel probability measures on \(V\); since \(V\)
is a complete separable metric space, every finite Borel measure on
\(V\) is Radon \cite{Ambrosio2014a}. The distribution of \(X_t\) is
then the measure \(\mu_t:=\mathbb P\circ X_t^{-1}\in\mathcal{P}(V)\). For
the deterministic evolution when \(B\equiv0\), let \(U_t:V\to V\) denote
the solution map that sends a point \(v\) at time \(0\) to the state at time
\(t\). Formally, it satisfies
\begin{equation}
    \label{eq:flow}
    U_t(v)=v+\int_0^t A\bigl(U_s(v)\bigr)\,ds,
    \qquad v\in V,
\end{equation}
which transports measures by push-forward:
\(\mu_t=(U_t)_\#\mu_0\).
Throughout, the push-forward of a measure \(\mu\) under a measurable map
\(\Phi\) is denoted by \(\Phi_\#\mu:=\mu\circ\Phi^{-1}\).

\subsection{Functional Derivatives and Fomin Derivative}
\label{subsec:RadonMeasures}
In the absence of a Lebesgue-type reference measure on $V$, the density
and integration-by-parts arguments below are developed relative to a
reference probability measure $\nu\in\mathcal{P}(V)$, which we
fix from now on. Measures arising from the dynamics are
represented relative to $\nu$ when needed; the measure-level objects defined
below do not depend on this choice of reference measure. To develop a differential calculus relative to $\nu$,
we use the middle space $H$ of the Gelfand triple
\eqref{eq:gelfand_triple} as the structured subspace of admissible
directions. When the reference measure $\nu$ is Gaussian, $H$ is naturally
identified with its Cameron--Martin space, i.e., the Hilbert space of
directions along which $\nu$ is quasi-invariant\cite{Bogachev1998}.

Since $V$ is a separable Hilbert space, $V^*$ is also separable. The continuous dense embedding implies that there exists a countable family $\{\ell_n\}_{n\in\mathbb{N}} \subset V^*$ of continuous linear functionals whose images under $j_H^*$ are total in $H$, namely
\[
    \overline{\mathrm{span}\{\,j_H^*(\ell_n) : n\in\mathbb{N}\,\}}^{\,H} = H.
\]
Applying Gram--Schmidt orthonormalization and, if necessary, replacing the functionals $\ell_n$ by finite linear combinations of the preceding ones, we write $e_n := j_H^*(\ell_n)$ and assume that $\{e_n\}_{n\in\mathbb{N}}$ is an orthonormal basis of $H$. The associated finite-rank projections
\begin{equation}
    \label{eq:projection}
    \pi_n : V \to H_n \subset H, \qquad
    \pi_n x := \sum_{i=1}^n \langle x, \ell_i\rangle_{V,V^*}\, e_i,
\end{equation}
where $H_n := \mathrm{span}\{e_1, \dots, e_n\} \subset H$, satisfy
$\pi_n(H)=H_n$; their restrictions to $H$ are the orthogonal projections
onto $H_n$.

With the pair $(H, V)$ and the measure $\nu$ established, we consider the class of smooth cylindrical test functions $\mathcal{F}C_b^\infty(V)$. A function $F: V \to \mathbb{R}$ belongs to this class if it is of the form:
\begin{equation*}
    F(v) = f\bigl(\langle v, \ell_1\rangle_{V, V^*}, \dots, \langle v, \ell_n\rangle_{V, V^*}\bigr), \quad v \in V,
\end{equation*}
where $\ell_1, \dots, \ell_n \in V^*$ are continuous linear functionals on $V$, and $f \in C_b^\infty(\mathbb{R}^n)$ is a smooth function with bounded derivatives. The Fr\'echet derivative of $F$ is naturally an element of $V^*$. Via the embedding $j_H^*: V^* \hookrightarrow H$, we represent this derivative as an element of $H$. The derivative along a direction $h \in H$ is given by
\[
    D_h F(v) = \sum_{i=1}^n \partial_i f\, \langle h, j_H^*(\ell_i) \rangle_{H},
\]
and the corresponding $H$-valued derivative is
\begin{equation*}
    D F(v) =\sum_{i=1}^n \partial_i f\bigl(\langle v, \ell_1\rangle_{V, V^*}, \dots, \langle v, \ell_n\rangle_{V, V^*}\bigr)\, j_H^*(\ell_i) \in H.
\end{equation*}
When the functionals are taken from the fixed total family above, so that
$e_i=j_H^*(\ell_i)$, these read
$D_hF(v)=\sum_i\partial_if\,\langle h,e_i\rangle_H$ and
$DF(v)=\sum_i\partial_if\,e_i$.

This setup allows us to define differentiability of $\nu$ in the sense of Fomin \cite{Dalecky1991, Bogachev1999}.

\begin{definition}[Fomin differentiable measure]
\label{def:Fomin_derivative}
    Let $\nu$ be a probability measure on $V$. We say that $\nu$ is
    \emph{Fomin differentiable along} $h \in H$ if there exists a function
    $\beta_h^\nu \in L^1(V, \nu)$ such that, for every
    $F\in\mathcal{F}C_b^\infty(V)$, we have
    \begin{equation*}
        \int_V D_h F(v)\,\nu(dv)
        = -\int_V F(v)\,\beta_h^\nu(v)\,\nu(dv).
    \end{equation*}
    The function $\beta_h^\nu$ is called the \emph{directional logarithmic
    derivative} of $\nu$ along $h$.
\end{definition}

\begin{definition}[Sobolev class of vector fields]
    \label{def:sobolev_class}
    Let $p\geq1$, let $E$ be a separable Hilbert space, and put
    $H_0:=j_H^*(V^*)$, which is dense in $H$. Assume that $\nu$ is Fomin
    differentiable along $H_0$. A Bochner-measurable map
    $F:V\to E$ belongs to $G^{p,1}(H,\nu,E)$ if $F\in L^p(\nu;E)$ and
    there is a strongly measurable operator field
    $DF:V\to L(H,E)$ such that, for every $h\in H_0$, the weak
    derivative $D_hF(v):=DF(v)h$ satisfies
    \begin{equation}
        \label{eq:weak_directional_derivative}
        \int_V\phi\,D_hF\,\rev{\nu(dv)}
        =-\int_V\left[(D_h\phi)F
        +\phi F\beta_h^\nu\right]\rev{\nu(dv)},
        \qquad \phi\in\mathcal{F}C_b^\infty(V),
    \end{equation}
    whenever the displayed Bochner integrals are defined, and
    $\|DF\|_{L(H,E)}\in L^p(\nu)$. Its norm is
    \[
        \|F\|_{G^{p,1}} := \|F\|_{L^p(\nu,E)} + \|DF\|_{L^p(\nu,L(H,E))}.
    \]
    For $E=\mathbb R$, we use the Riesz identification
    $L(H,\mathbb R)\simeq H$, so this notation agrees with the
    $H$-valued derivative introduced above.
    This is the stochastic Sobolev class of
    \cite[Definition~3.1]{Bogachev1999}. Pointwise differentiability along
    $H$ with the same integrability is a sufficient, but not necessary,
    condition for membership.
\end{definition}

\begin{definition}[Divergence with respect to a measure]
    \label{def:divergence}
    Let $\zeta$ be a Fomin differentiable probability measure on $V$ and
    let $A:V\to H$ be a vector field. We say that $A$ belongs to
    $\mathrm{dom}(\delta_\zeta)$ if there exists a unique function
    $\delta_\zeta A\in L^1(\zeta)$ satisfying
    \begin{equation}
        \label{eq:divergence}
        \int_V \langle DF(v),A(v)\rangle_H\,\rev{\zeta(dv)}
        =-\int_V F(v)\,\delta_\zeta A(v)\,\rev{\zeta(dv)}
    \end{equation}
    for every $F\in\mathcal{F}C_b^\infty(V)$.
\end{definition}
 When $A(v)\equiv h$, comparison with
    Definition~\ref{def:Fomin_derivative} gives
    $\delta_\zeta A=\beta_h^\zeta$.

The solution map \eqref{eq:flow} induces an operator on observables:
applying the chain rule to \(\tau\mapsto F(U_\tau(v))\) gives
\begin{equation}
    \label{eq:drift_generator}
    (\mathcal LF)(v):=\langle DF(v),A(v)\rangle_H,
    \qquad F\in\mathcal{F}C_b^\infty(V),
\end{equation}
the drift generator of the deterministic evolution. The measure-level
evolution is described by duality from such operators.

\begin{definition}[Measure-valued adjoint on probability measures]
    \label{def:measure_adjoint}
    Let \(\zeta\in\mathcal{P}(V)\) and let
    \(\mathcal L:\mathcal{F}C_b^\infty(V)\to L^1(\zeta)\) be an
    observable generator, such as the drift generator
    \eqref{eq:drift_generator}; the stochastic evolution of
    Section~\ref{sec:main2} adds a second-order part. Its distributional adjoint at \(\zeta\) is the
    cylindrical functional defined by
    \begin{equation}
        \label{eq:measure_adjoint}
        \bigl(\mathcal L^*\zeta\bigr)[F]
        :=
        \int_V\mathcal LF\,\rev{\zeta(dv)},
        \qquad F\in\mathcal{F}C_b^\infty(V).
    \end{equation}
\end{definition}
If the generator is conservative (i.e., $\mathcal L\mathbf{1} = 0$), the total mass of $\mathcal L^*\zeta$ is zero, since $(\mathcal L^*\zeta)(V) = \int_V \mathcal L\mathbf{1}\,\rev{\zeta(dv)} = 0$.  A curve of measures
    \((\zeta_\tau)\subset\mathcal{P}(V)\) is said to be generated by
    \(\mathcal L\) if, for every \(F\in\mathcal{F}C_b^\infty(V)\), the
    function \(\tau\mapsto\int_V F\,\rev{\zeta_\tau(dv)}\) is locally absolutely
    continuous with derivative
    \[
        \frac{d}{d\tau}\int_VF\,\rev{\zeta_\tau(dv)}
        =\bigl(\mathcal L^*\zeta_\tau\bigr)[F]
        =\int_V\mathcal LF\,\rev{\zeta_\tau(dv)}.
    \]
    In particular, the push-forward curve
    \(\zeta_\tau=(U_\tau)_\#\zeta\) of the solution map \eqref{eq:flow} is
    generated by the drift generator \eqref{eq:drift_generator}, i.e.,
    \[
        \frac{d}{d\tau}\int_V F\,\rev{\zeta_\tau(dv)}
        =\bigl(\mathcal L^*\zeta_\tau\bigr)[F]
        =\int_V\langle DF,A\rangle_H\,\rev{\zeta_\tau(dv)}.
    \]

    If $\zeta(dv)=r(v)\nu(dv)$ and $\mathcal L^*\zeta$ is absolutely continuous
    with respect to $\nu$, its density is denoted by
    $\mathcal L^*_{\nu}r$. Thus
    \(
        (\mathcal L^*\zeta)(dv)
        =\bigl(\mathcal L^*_{\nu}r\bigr)(v)\,\nu(dv)
    \).
\subsection{Information Flow and Causality}
\label{subsec:infoFlowAndCausality}

This paper uses the information-flow concept introduced in \cite{Liang2005} and the formalism developed in \cite{Liang2016}. The core idea is to quantify information transfer between components of a finite-dimensional dynamical system through a freeze operation, as introduced in \cite{Liang2016}.

For clarity, we adopt notation consistent with Liang's formalism in \cite{Liang2016}. Specifically, $\excl{i}$ indicates exclusion of the \( i \)-th variable. For example,
\begin{align*}
&{x}_{\excl{i}} = (x_1, x_2, \dots, x_{i-1}, x_{i+1}, \dots, x_{n-1}, x_n)^{\top}, \\
&{A}_{\excl{i}} = (A_1, A_2, \dots, A_{i-1}, A_{i+1}, \dots, A_{n-1}, A_n)^{\top}.
\end{align*}
Additionally, we use $\rho({x})$ to represent the joint density of all variables, $\rho_{i\mid j}$ to denote the conditional density of variable \( i \) given \( j \), and $\rho_{\excl{i}}$ to indicate the joint density of ${x}_{\excl{i}}$. Specifically,
\[
    \rho_{\excl{i}} = \int_{\mathbb{R}} \rho(x)\,dx_i.
\]
Based on the differential entropy $S(\rho)=-\int\rho(x)\log\rho(x)\,dx$ of a continuous random variable with density $\rho$, we recall the information flow characterization from Liang \cite{Liang2016}.

In the finite-dimensional case of \eqref{eq:spde}, the state $X_t$ takes values in $\mathbb{R}^n$ and the driving Wiener process $w$ takes values in $\mathbb{R}^m$. Denote the corresponding finite-dimensional drift and diffusion by
$A(x)$ and $B(x)=\left(b_{ij}(x)\right)$, respectively. In the
formulation of Liang, the information flow from $x_j$ to
$x_i$ is
\begin{equation*}
    T_{j \to i} = -\int_{\mathbb{R}^{n}}\rho_{j \mid i}\left(x_j \mid x_i\right)
    \partial_{x_i}\!\left(A_i\rho_{\excl{j}}\right)\,dx
    + \frac{1}{2}\int_{\mathbb{R}^{n}}\rho_{j \mid i}\left(x_j \mid x_i\right)
    \partial_{x_i}^{2}\!\left(g_{ii}\rho_{\excl{j}}\right)\,dx,
\end{equation*}
\begin{revblock}
For direct comparison with the infinite-dimensional formulas below, integration by parts, with vanishing boundary contributions, separates this expression into drift and diffusion contributions:
\begin{equation*}
    \begin{aligned}
        T_{j\to i}
        &=T_{j\to i}^{(A)}+T_{j\to i}^{(B)},\\
        T_{j\to i}^{(A)}
        &:=\int_{\mathbb R^n}
        A_i\rho_{\excl{j}}\,
        \partial_{x_i}\rho_{j\mid i}\,dx,\\
        T_{j\to i}^{(B)}
        &:=\frac12\int_{\mathbb R^n}
        g_{ii}\rho_{\excl{j}}\,
        \partial_{x_i}^2\rho_{j\mid i}\,dx.
    \end{aligned}
\end{equation*}
The superscripts \((A)\) and \((B)\) identify the drift and diffusion terms, respectively.
\end{revblock}
\rev{Here,} $g_{ii}$ is the $i$-th diagonal component of the diffusion matrix
${B}{B}^{\top}$. We recall this formula only as finite-dimensional
background; the infinite-dimensional information flow studied in this paper
is introduced later at the measure level.

%% file: sections/main1.tex
\section{Infinite-Dimensional Liouville Equation}
\label{sec:infiniteLiouville}
The Liang formalism begins with the Liouville equation of finite dimensionality. In this study, we need to extend the function space to an infinite setting.
We first establish an
analytical framework in which the measures $\mu_t$ are absolutely
continuous with respect to a certain reference measure $\nu$. This provides the
Radon--Nikodym density representations and the associated entropy functionals are well
defined. In finite dimensions, the Lebesgue measure provides the reference
measure, but an infinite-dimensional Hilbert space has no such reference
measure.

Recall that we work in a Hilbert-space setting, as introduced in
Section~\ref{subsec:stochastic_evolution}. The state space is $V$, the
space of admissible directions is $H$, and
$V^*\hookrightarrow H\hookrightarrow V$. Fix an initial time
$t\in[0,T]$ and initialize the deterministic evolution with a random
state \(v(t)\sim\mu_t\).
\begin{equation}
    \label{eq:abstract_cauchy_final}
    \frac{dv(t+\tau)}{d\tau}=A\bigl(v(t+\tau)\bigr).
\end{equation}
Over the evolution interval $\tau$, the measure \(\mu_t\) is transported
by the deterministic evolution map \(U_\tau\) via push-forward:
\begin{equation}
    \label{eq:flow_final}
    \mu_{t+\tau}=(U_\tau)_\#\mu_t.
\end{equation}
The associated observable generator is the drift generator
\eqref{eq:drift_generator}.

We impose the differentiability and approximation conditions used in
\cite{Bogachev1999}, directly relative to $\mu_t$.

\begin{assumption}[Differentiability of the measure $\mu_t$]
    \label{assump:mu_diff}
    The measure $\mu_t$ is Fomin differentiable along every $h\in H$, with
    $\beta_h^{\mu_t}\in L^1(\mu_t)$. For every $h\in H$, there is $c(h)>0$ such
    that
    \begin{equation}
        \label{eq:reference_fomin_bound}
        \int_V e^{c(h)|\beta_h^{\mu_t}|}\,d\mu_t<\infty.
    \end{equation}
\end{assumption}

\begin{assumption}[Regularity of the vector field]
    \label{assump:A_reg}
    The drift $A:V\to H$ belongs to $G^{a,1}(H,\mu_t,H)$ for some $a>1$, and
    \begin{equation}
        \label{eq:drift_derivative_bound}
        \int_V e^{\lambda\|DA(v)\|_{L(H)}}\,d\mu_t(v)<\infty
    \end{equation}
    for every $\lambda>0$.
\end{assumption}

\begin{assumption}[Uniform bound on projected divergences]
    \label{assump:div_bound}
    For every $n$, $\pi_nA\in\operatorname{dom}(\delta_{\mu_t})$, and for every
    $\lambda>0$,
    \begin{equation}
        \label{eq:projected_divergence_bound}
        \sup_n\int_V
        e^{\lambda|\delta_{\mu_t}(\pi_nA)|}\,d\mu_t<\infty.
    \end{equation}
\end{assumption}

\begin{theorem}[Flow solution and absolute continuity {\cite[Theorems~4.3--4.4]{Bogachev1999}}]
    \label{thm:Liouville_infinite}
    Fix $t\in[0,T]$. Under
    Assumptions~\ref{assump:mu_diff}--\ref{assump:div_bound}, there is a
    unique admissible solution map $(U_\tau)_{\tau\in\mathbb R}$, and
    \begin{equation}
        \label{eq:local_transport_absolute_continuity}
        \mu_{t+\tau}\ll\mu_t,
        \qquad \tau\in\mathbb R.
    \end{equation}
    For every $p>1$, the density
    \(
        g_t(v,\tau):=\frac{d\mu_{t+\tau}}{d\mu_t}(v)
    \)
    has a jointly measurable version whose trajectories are continuous in
    $\tau$ for $\mu_t$-a.e.\ $v$, with $g_t(\cdot,0)=1$, and
    \(g_t\in L^\infty([-R,R];L^p(\mu_t))\)
    for every $R<\infty$.
\end{theorem}

By this theorem, we know that under certain assumptions, at each time $t$, the reference measure  exists, since we can at least take $\nu = \mu_t$. Then the density $g_t(v,\tau) = \frac{d\mu_{t+\tau}}{d\mu_t}(v)$ is well defined.

\begin{corollary}[Liouville equation in infinite dimension]
    \label{cor:local_liouville}
    Under the hypotheses of Theorem~\ref{thm:Liouville_infinite}, for
    every $F\in\mathcal{F}C_b^\infty(V)$, the map
    $\tau\mapsto\int_VF\,d\mu_{t+\tau}$ is locally absolutely continuous,
    with derivative
    \begin{equation}
        \label{eq:weak_measure_evolution}
        \frac{d}{d\tau}\int_VF\,d\mu_{t+\tau}
        =\int_V\langle DF,A\rangle_H\,d\mu_{t+\tau}.
    \end{equation}
    In cylindrical weak notation,
    \begin{equation}
        \label{eq:measure_liouville}
        \partial_\tau\mu_{t+\tau}=\mathcal L^*\mu_{t+\tau}.
    \end{equation}
    Moreover, $A\in\operatorname{dom}(\delta_{\mu_t})$, and the initial-time
    forward variation is the finite signed measure
    \begin{equation}
        \label{eq:initial_measure_adjoint}
        (\mathcal L^*\mu_t)(dv)
        =-\delta_{\mu_t}A(v)\,\mu_t(dv).
    \end{equation}
    Relative to $\mu_t$, the weak equation has the distributional density
    representation
    \begin{equation}
        \label{eq:local_Liouville}
        \partial_\tau g_t(\cdot,\tau)
        =-\delta_{\mu_t}\bigl(g_t(\cdot,\tau)A\bigr).
    \end{equation}
\end{corollary}

\begin{proof}
    For $F\in\mathcal{F}C_b^\infty(V)$, the push-forward identity and chain
    rule give
    \begin{align*}
        \frac{d}{d\tau}\int_VF\,d\mu_{t+\tau}
        =\frac{d}{d\tau}\int_VF(U_\tau(v))\,d\mu_t(v)
        =\int_V\langle DF,A\rangle_H\,d\mu_{t+\tau}.
    \end{align*}
    The interchange follows from the $L^p$-bounds for $g_t$,
    H\"older's inequality, and $A\in L^a(\mu_t;H)$. This proves
    \eqref{eq:weak_measure_evolution} and \eqref{eq:measure_liouville}.

    Integration by parts at $\tau=0$
    gives \eqref{eq:initial_measure_adjoint}. At a general evolution time,
    the same weak identity reads
    \[
        \bigl(\mathcal L^*\mu_{t+\tau}\bigr)[F]
        =\int_VF\,
        \bigl[-\delta_{\mu_t}(g_tA)\bigr]\,d\mu_t,
    \]
    which is \eqref{eq:local_Liouville} in the distributional sense.
\end{proof}

At each fixed initial time \(t\), the choice \(\nu=\mu_t\) is
admissible, since Theorem~\ref{thm:Liouville_infinite} gives
\(\mu_{t+\tau}\ll\mu_t\). To keep the subsequent density calculations
general, however, we use \(\nu\) below as a generic admissible reference
measure satisfying \(\mu_t\ll\nu\). The choice \(\nu=\mu_t\) is available
at each fixed initial time \(t\), but we do not impose it here.

\begin{corollary}[Reference-measure density representation]
    \label{cor:reference_liouville}
    Under the hypotheses of Theorem~\ref{thm:Liouville_infinite}, let $\nu$
    be any probability measure satisfying $\mu_t\ll\nu$, and write
    \[
        \rho(v,t):=\frac{d\mu_t}{d\nu}(v).
    \]
    Then, for every $\tau\in\mathbb R$,
    \begin{equation}
        \label{eq:local_absolute_continuity}
        \mu_{t+\tau}\ll\mu_t\ll\nu,
        \qquad \tau\in\mathbb R.
    \end{equation}
    The density of the transported measure relative to $\nu$ is
    \begin{equation}
        \label{eq:density_chain_rule}
        \rho(v,t+\tau)
        :=\frac{d\mu_{t+\tau}}{d\nu}(v)
        =g_t(v,\tau)\rho(v,t).
    \end{equation}
    It satisfies
    \begin{equation}
        \label{eq:Liouville}
        \partial_\tau\rho(\cdot,t+\tau)
        =-\delta_\nu\bigl(\rho(\cdot,t+\tau)A\bigr)
    \end{equation}
    on the cylindrical core in the distributional weak sense. The admissible
    choice $\nu=\mu_t$ reduces \eqref{eq:density_chain_rule} to
    $\rho(\cdot,t+\tau)=g_t(\cdot,\tau)$.
    At the initial time $t$, the density-side representation of the measure-valued
    adjoint is the
    $L^1(\nu)$ function
    \begin{equation}
        \label{eq:initial_density_adjoint}
        \mathcal L_\nu^*\rho(\cdot,t)
        =-\delta_{\mu_t}A\,\rho(\cdot,t).
    \end{equation}
\end{corollary}
\begin{proof}
    The absolute-continuity chain follows from
    Theorem~\ref{thm:Liouville_infinite}. The Radon--Nikodym chain rule gives
    \eqref{eq:density_chain_rule}. For every cylindrical $F$,
    \begin{align*}
        \frac{d}{d\tau}\int_VF\rho(\cdot,t+\tau)\,d\nu
        =\frac{d}{d\tau}\int_VF\,d\mu_{t+\tau} =\int_V\mathcal LF\,d\mu_{t+\tau}=\int_V\langle DF,A\rangle_H
        \rho(\cdot,t+\tau)\,d\nu.
    \end{align*}
    Thus \eqref{eq:Liouville} holds with the distributional divergence
    defined by
    \[
        \bigl[-\delta_\nu(\rho A)\bigr][F]
        :=\int_V\langle DF,A\rangle_H\rho\,d\nu.
    \]
    Equation~\eqref{eq:initial_density_adjoint} follows from
    \eqref{eq:initial_measure_adjoint} and
    $d\mu_t=\rho(\cdot,t)d\nu$.
    If, in addition, $\nu$ is Fomin differentiable and
    $\rho(\cdot,t+\tau)A\in\operatorname{dom}(\delta_\nu)$, this
    distribution is represented by its $L^1(\nu)$ density.
\end{proof}

\begin{remark}[Non-Autonomous Vector Fields]
    \label{rem:non_autonomous}
    Theorem~\ref{thm:Liouville_infinite} extends to time-dependent
    vector fields $A_t:V\to H$ provided the dependence on $t$ is
    sufficiently regular. As noted in \cite[Remark~7.6(i)]{Bogachev1999},
    the non-autonomous case can be reduced to an autonomous system
    on the extended state space $[0,T]\times V$, which satisfies the
    same absolute-continuity conditions under uniform bounds on
    $A_t$ and its divergence.
\end{remark}

%% file: sections/main2.tex
\section{Information Flow in the Rigorous Sense and Reference Invariance}
\label{sec:main2}

Many physical systems are organized by a few dominant scales or modes, and the key question is how these modes influence each other. Although the state space is infinite-dimensional, the interactions that matter are typically between finite-dimensional subspaces. This section develops the framework for quantifying such directional interactions.

\subsection{General intrinsic information flow}

Fix an initial time \(t\). Unless the dependence on \(t\) is needed explicitly, we suppress the initial-time subscript from subspace marginals and conditionals, writing for instance
\[
    \mu_{\alpha_j}^{\alpha_i}:=\mu_{t,\alpha_j}^{\alpha_i},
    \qquad
    \mu_{\excl{\alpha_j}}:=\mu_{t,\excl{\alpha_j}},
    \qquad
    \rho_{\alpha_j\mid\alpha_i}:=\rho_{\alpha_j\mid\alpha_i}(\cdot,t).
\]

For deterministic dynamics, the required local absolute continuity and weak
evolution follow from Section~\ref{sec:infiniteLiouville}. The stochastic
realization is obtained later from the probability-flow adjoint identity.

Before proposing the information flow, we first consider the marginal density. Recall the orthonormal basis $\{e_k\}_{k=1}^\infty$ of $H$ constructed in Section~\ref{subsec:RadonMeasures} from a total family of functionals by Gram--Schmidt. For any finite index set $\alpha = \{i_1, i_2, \ldots, i_n\} \subset \mathbb{N}$, we define the associated projection operator $\pi_{\alpha}: V \to H_{\alpha}$, where $H_{\alpha} = \mathrm{span}\{e_i : i \in \alpha\}$. Let $\nu_{\alpha} ={(\pi_{\alpha})}_\# \nu = \nu \circ \pi_{\alpha}^{-1}$ denote the pushforward measure of $\nu$ on the finite-dimensional subspace $H_{\alpha}$. By the disintegration theorem, the marginal density $\rho_{\alpha}$ with respect to the projected reference measure $\nu_\alpha$ is given by:
\begin{equation}
    \label{eq:marginal_density}
    \rho_{\alpha}(y) = \int_{K_{\alpha}} \rho(y+z, t)\, d\nu^{\alpha}(z;y),
\end{equation}
where $K_{\alpha} = \ker(\pi_{\alpha}) \subset V$ is the kernel of $\pi_{\alpha}$, and $\nu^{\alpha}(\cdot;y)$ is the reference conditional measure on the affine slice $y + K_{\alpha}$ obtained by disintegrating $\nu$ over $H_{\alpha}$.
For $\tau>0$, the same marginalization applied to
$\rho(\cdot,t+\tau)$ is denoted by
$\rho_\alpha(\cdot,\tau)$, with
$\rho_\alpha(\cdot,0)=\rho_\alpha$.

On the direct sum \(H_{\alpha_i}\oplus H_{\alpha_j}\), write
\[
    \nu_{\alpha_i\alpha_j}(dv_{\alpha_i},dv_{\alpha_j})
    =
    \nu_{\alpha_j}^{\alpha_i}
    (dv_{\alpha_j};v_{\alpha_i})\,
    \nu_{\alpha_i}(dv_{\alpha_i}).
\]
Then, for \(\nu_{\alpha_i}\)-a.e.\ \(v_{\alpha_i}\),
\(\rho_{\alpha_j\mid\alpha_i}
:=\rho_{\alpha_i\alpha_j}/\rho_{\alpha_i}\) is the density of the original
conditional distribution \(\mu_{\alpha_j}^{\alpha_i}(\cdot;v_{\alpha_i})\)
relative to \(\nu_{\alpha_j}^{\alpha_i}(\cdot;v_{\alpha_i})\).
Equivalently, the original conditional distribution is
\[
    \mu_{\alpha_j}^{\alpha_i}
    (dv_{\alpha_j};v_{\alpha_i})
    :=
    \rho_{\alpha_j\mid\alpha_i}(v_{\alpha_i},v_{\alpha_j})\,
    \nu_{\alpha_j}^{\alpha_i}
    (dv_{\alpha_j};v_{\alpha_i}).
\]
For notational simplicity, we may suppress the explicit dependence on \(v_{\alpha_i}\) in the conditional measure, writing \(\mu_{\alpha_j}^{\alpha_i}\) when the context is clear.

Consider two finite-dimensional subspaces $H_{\alpha_i}$ and $H_{\alpha_j}$ with $H_{\alpha_i} \perp H_{\alpha_j}$. The information flow entails quantifying the rate of entropy change in the target subspace $H_{\alpha_i}$ due to the source subspace $H_{\alpha_j}$. At the fixed time $t$, the original target entropy (in the Shannon sense) on the evolution interval of concern is
\begin{equation}
    S_{\alpha_i}(\tau)
    =-\int_{H_{\alpha_i}}
    \rho_{\alpha_i}(y,\tau)
    \log\rho_{\alpha_i}(y,\tau)\,d\nu_{\alpha_i}(y)
    =-\int_V\rho(v,t+\tau)
    \log\rho_{\alpha_i}(v,\tau)\,d\nu(v).
\end{equation}
A key step in the rigorous formalism of information flow is  the operation of \emph{freeze} from Liang's previous work
\cite{Liang2016}. Let
$H_{\excl{\alpha_j}}:=H_{\alpha_j}^{\perp}=H\cap K_{\alpha_j}$, and define
the complementary projection by
\[
    \pi_{\excl{\alpha_j}}:V\to K_{\alpha_j},
    \qquad
    \pi_{\excl{\alpha_j}}v:=v-\pi_{\alpha_j}v.
\]
Its restriction to \(H\) is the orthogonal projection onto
\(H_{\excl{\alpha_j}}\).

\begin{definition}[Freeze operation]
    \label{def:freeze_operation}
    Fix a finite index set \(\alpha_j\) and a parameter value
    \(v_{\alpha_j}\in H_{\alpha_j}\). The symbol
    \({}^{\excl{v_{\alpha_j}}}\) denotes the freeze operation at
    \(v_{\alpha_j}\): it treats the \(H_{\alpha_j}\)-component of the
    argument of a vector field as this fixed parameter. On a vector field
    \(A:V\to H\) and its observable generator \(\mathcal L\), it acts by
    \begin{align*}
        &{}^{\excl{v_{\alpha_j}}}\!A(z)
        :=\pi_{\excl{\alpha_j}}A(v_{\alpha_j}+z),
        \qquad z\in K_{\alpha_j},\\
       & \bigl({}^{\excl{v_{\alpha_j}}}\!\mathcal L\bigr)\varphi(z)
        :=
        \bigl[
        \mathcal L\bigl(\varphi\circ\pi_{\excl{\alpha_j}}\bigr)
        \bigr](v_{\alpha_j}+z)=\bigl\langle
        D_{\excl{\alpha_j}}\varphi(z),
        {}^{\excl{v_{\alpha_j}}}\!A(z)
        \bigr\rangle_{H_{\excl{\alpha_j}}}.
    \end{align*}
    Whenever its adjoint is represented by a finite signed Borel measure on
    \(K_{\alpha_j}\), that measure is characterized by
    \[
        \int_{K_{\alpha_j}}\varphi\,
        d\!\left[\bigl({}^{\excl{v_{\alpha_j}}}\!\mathcal L\bigr)^*\zeta\right]
        :=
        \int_{K_{\alpha_j}}
        \bigl({}^{\excl{v_{\alpha_j}}}\!\mathcal L\bigr)
        \varphi(z)\,\zeta(dz).
    \]
    Here \(\varphi\in\mathcal{F}C_b^\infty(K_{\alpha_j})\),
    \(D_{\excl{\alpha_j}}\) is the derivative along
    \(H_{\excl{\alpha_j}}\), and \(\zeta\) is a finite Borel measure on
    \(K_{\alpha_j}\). Thus every value \(v_{\alpha_j}\) selects a definite
    vector field, generator, and adjoint on the complementary state space.
\end{definition}

Freezing is essentially similar to the information-flow counterpart of Pearl's hard intervention
\cite{Pearl2000}, but it is also different in that the source block is not set to
a constant. It remains a random variable of the original system and enters the
frozen dynamics on \(K_{\alpha_j}\) only through the parameter
\(v_{\alpha_j}\); the contraction in the forthcoming Theorem~\ref{thm:info_flow_general}
then averages this parameter over the marginal \(\mu_{\alpha_j}\).

For every initial time $t$, define the projected marginal and its
reference measure by
\[
    \mu_{\excl{\alpha_j}}
    :=(\pi_{\excl{\alpha_j}})_{\#}\mu_t,
    \qquad
    \nu_{\excl{\alpha_j}}
    :=(\pi_{\excl{\alpha_j}})_{\#}\nu.
\]
Whenever \(\mu_{\excl{\alpha_j}}\ll\nu_{\excl{\alpha_j}}\), write
\[
    \rho_{\excl{\alpha_j}}(z)
    :=\frac{d\mu_{\excl{\alpha_j}}}
    {d\nu_{\excl{\alpha_j}}}(z),
    \qquad z\in K_{\alpha_j},
\]
and use the same symbol for its pullback to \(V\). Thus the comparison
construction starts from the measure of the evolving components, not from the
conditional distribution given \(v_{\alpha_j}\). Let \(\widetilde U_\tau\) denote the solution map
on \(K_{\alpha_j}\) generated by
\({}^{\excl{v_{\alpha_j}}}\!A\).  For each fixed frozen parameter,
we then have:
\begin{equation}
    \label{eq:frozen_comparison_measure}
    \widetilde{\mu}_{\excl{\alpha_j}}(\cdot,\tau)
    :=(\widetilde U_\tau)_\#
    \mu_{\excl{\alpha_j}},
    \qquad
    \widetilde{\mu}_{\excl{\alpha_j}}(\cdot,0)=\mu_{\excl{\alpha_j}}.
\end{equation}
If this measure has density
$\widetilde{\rho}_{\excl{\alpha_j}}(\cdot,\tau)$ relative to
$\nu_{\excl{\alpha_j}}$, then adjoint duality gives, in the weak sense,
\begin{equation}
    \label{eq:frozen_density_evolution}
    \partial_\tau\widetilde{\rho}_{\excl{\alpha_j}}
    =\bigl({}^{\excl{v_{\alpha_j}}}\!\mathcal L\bigr)^*_{
    \nu_{\excl{\alpha_j}}}
    \widetilde{\rho}_{\excl{\alpha_j}},
    \qquad
    \widetilde{\rho}_{\excl{\alpha_j}}(\cdot,0)
    =\rho_{\excl{\alpha_j}}.
\end{equation}
Let
\(\widetilde{\mu}_{\alpha_i}(\cdot,\tau)\) denote the
\(H_{\alpha_i}\)-marginal of this freeze comparison measure.
The frozen \(H_{\alpha_i}\)-marginal density is
\[
    \widetilde{\rho}_{\alpha_i}(\cdot,\tau)
    :=
    \frac{d\widetilde{\mu}_{\alpha_i}(\cdot,\tau)}
    {d\nu_{\alpha_i}}.
\]
With
$K_{\alpha_i\alpha_j}:=K_{\alpha_i}\cap K_{\alpha_j}$, disintegrate the
projected reference measure over \(H_{\alpha_i}\) as
\[
    \nu_{\excl{\alpha_j}}(dz)
    =\nu_{\excl{\alpha_j}}^{\alpha_i}
    (dw;v_{\alpha_i})\,\nu_{\alpha_i}(dv_{\alpha_i}),
    \qquad z=v_{\alpha_i}+w.
\]
Here \((\pi_{\alpha_i})_\#\nu_{\excl{\alpha_j}}=\nu_{\alpha_i}\) by the
orthogonality of \(H_{\alpha_i}\) and \(H_{\alpha_j}\). Consequently,
\[
    \widetilde{\rho}_{\alpha_i}(v_{\alpha_i},\tau)
    =\int_{K_{\alpha_i\alpha_j}}
    \widetilde{\rho}_{\excl{\alpha_j}}(v_{\alpha_i}+w,\tau)\,
    \nu_{\excl{\alpha_j}}^{\alpha_i}
    (dw;v_{\alpha_i}).
\]
At the initial time this gives
\(\widetilde{\rho}_{\alpha_i}(\cdot,0)
=\rho_{\alpha_i}\). For $\tau>0$ the variation of
\(\widetilde{\rho}_{\alpha_i}\) is generated by the operator induced by
the freeze operation, not by the original measure evolution.

With this convention, the comparison is evaluated at a
common evolution time \(\tau\) started from the initial time \(t\). The first
factor below is the true joint density evolved under the original dynamics,
whereas the logarithmic factor is the freeze comparison density
pulled back to the full space. This is why the functional is a
joint-space pseudo-entropy rather than the entropy of a marginal measure. Since \(\tau\geq0\), derivatives at
\(\tau=0\) are understood as right derivatives. We define
\begin{equation}
    \label{eq:frozen_entropy_functional}
    \widetilde{S}_{\alpha_i}(\tau)
    = -\int_V \rho(v,t+\tau)\,
    \log \widetilde{\rho}_{\alpha_i}(v,\tau)\, d\nu(v).
\end{equation}

Under the hypotheses of Theorem~\ref{thm:Liouville_infinite}, and for the
reference measure chosen above, $\mu_t\ll\nu$, and its density
$\rho(v,t)=d\mu_t/d\nu$ satisfies \eqref{eq:Liouville} weakly. The entropy
calculation uses logarithmic marginal densities as test
functions and requires the following admissibility conditions.

\begin{assumption}[Entropy and initial-variation admissibility]
    \label{assump:entropy_wellposed}
    For the fixed initial time $t$, the finite-dimensional subspaces
    $H_{\alpha_i}$ and $H_{\alpha_j}$, and the evolution interval used
    below:
    \begin{enumerate}[label=(\roman*)]
        \item The entropy and pseudo-entropy functionals are finite and
        right differentiable at the initial time. The differentiations,
        disintegrations, and marginalizations to $H_{\alpha_i}$ used below may be
        interchanged with integration.
        \item The frozen  density
        $\widetilde{\rho}_{\excl{\alpha_j}}(\cdot,\tau)$ is
        differentiable at $\tau=0$ in the weak sense prescribed by
        \eqref{eq:frozen_density_evolution}. Its initial-time derivative has an
        $L^1(\nu_{\excl{\alpha_j}})$ representative, may be passed
        through the marginalization to $H_{\alpha_i}$, and gives an integrable
        pseudo-entropy pairing.
    \end{enumerate}
\end{assumption}

A useful sufficient class for
Assumption~\ref{assump:entropy_wellposed} is obtained when, for some
\(\varepsilon>0\) and conjugate exponents \(p,q>1\), the original and
parameterized frozen density paths are \(C^1\) in time
with values in their
respective \(L^q\) spaces, the marginal densities on \(H_{\alpha_i}\) remain
positive, and the logarithms and density ratios occurring in the entropy
derivatives are uniformly \(L^p\)-integrable on \([0,\varepsilon]\).
Marginalization is then an \(L^q\)-contractive conditional expectation, so it
commutes with the time
derivative, while H\"older's inequality justifies the entropy pairings. This
class includes smooth positive densities bounded above and away from zero on
compact projected state spaces and, locally, nondegenerate Gaussian
marginals with uniformly comparable covariance matrices.

Because \(\mu_t\ll\nu\), their pushforward marginals are absolutely continuous
with respect to their projected reference measures. The conditional density
\(\rho_{\alpha_j\mid\alpha_i}
 =\rho_{\alpha_i\alpha_j}/\rho_{\alpha_i}\) is therefore well-defined for
$\mu_{\alpha_i}$-almost every $v_{\alpha_i}$.

\begin{assumption}[Frozen vector-field regularity]
    \label{assump:frozen_structure}
    For every initial time \(t\) and for
    $\mu_{\alpha_j}$-a.e. frozen parameter $v_{\alpha_j}$, the
    parameterized frozen field satisfies the analogues of
    Assumptions~\ref{assump:A_reg} and~\ref{assump:div_bound} on
    $K_{\alpha_j}$ with the measure $\mu_{\excl{\alpha_j}}$ at the initial time.
    Its cylindrical approximations and solution maps can be chosen jointly
    measurable in the frozen parameter.
\end{assumption}
\begin{proposition}[Absolute continuity of the frozen measure]
    \label{prop:frozen_liouville_hypotheses}
    Under Assumption~\ref{assump:mu_diff}, the projected measure
    \(\mu_{\excl{\alpha_j}}=(\pi_{\excl{\alpha_j}})_\#\mu_t\) is Fomin
    differentiable along every \(h\in H_{\excl{\alpha_j}}\). Its logarithmic
    derivative is
    \[
        \beta_h^{\mu_{\excl{\alpha_j}}}(z)
        =\mathbb E_{\mu_t}\!\left[
        \beta_h^{\mu_t}\mid\pi_{\excl{\alpha_j}}=z\right]
    \]
    and has the exponential integrability inherited from \(\mu_t\). If
    Assumption~\ref{assump:frozen_structure} holds, then
    Theorem~\ref{thm:Liouville_infinite} applies on \(K_{\alpha_j}\) and
    yields, for \(\mu_{\alpha_j}\)-a.e.\ frozen parameter and every
    \(\tau\in\mathbb R\) in the autonomous deterministic case,
    \begin{equation}
        \label{eq:frozen_absolute_continuity}
        \widetilde{\mu}_{\excl{\alpha_j}}(\cdot,\tau)
        \ll\mu_{\excl{\alpha_j}}.
    \end{equation}
    The family is jointly measurable and satisfies the weak frozen
    Liouville equation. If \(\mu_t\ll\nu\), then
    \(\mu_{\excl{\alpha_j}}\ll\nu_{\excl{\alpha_j}}\), so the
    family also has the reference density representation used above.
\end{proposition}
\begin{proof}
    Let \(h\in H_{\excl{\alpha_j}}\) and
    \(\varphi\in\mathcal{F}C_b^\infty(K_{\alpha_j})\). Applying the
    integration-by-parts identity for \(\mu_t\) to
    \(F=\varphi\circ\pi_{\excl{\alpha_j}}\) gives
    \begin{equation*}
\begin{aligned}
\int_{K_{\alpha_j}} D_h\varphi(z)\,
\mu_{\excl{\alpha_j}}(dz)
&=\int_V D_hF(v)\,\mu_t(dv)\\
&=-\int_V F(v)\beta_h^{\mu_t}(v)\,\mu_t(dv)\\
&=-\int_{K_{\alpha_j}}\varphi(z)\,
  \mathbb E_{\mu_t}\!\left[
    \beta_h^{\mu_t}\mid
    \pi_{\excl{\alpha_j}}=z
  \right]\,
  \mu_{\excl{\alpha_j}}(dz).
\end{aligned}
\end{equation*}
    This proves the stated logarithmic derivative. Jensen's inequality for
    conditional expectations yields
    \[
        \int_{K_{\alpha_j}}
        e^{c(h)|\beta_h^{\mu_{\excl{\alpha_j}}}(z)|}
        \,d\mu_{\excl{\alpha_j}}(z)
        \le \int_V e^{c(h)|\beta_h^{\mu_t}(v)|}\,d\mu_t(v)<\infty.
    \]
    Under Assumption~\ref{assump:frozen_structure},
    Theorem~\ref{thm:Liouville_infinite}
    applied on \(K_{\alpha_j}\) gives
    \eqref{eq:frozen_absolute_continuity} and the weak frozen density
    equation. Joint
    measurability follows from the measurable frozen solution map and
    the measurable Radon--Nikodym theorem for parameterized dominated measures.
\end{proof}

Because $\widetilde{S}_{\alpha_i}$ contains the product
$\rho\log\widetilde{\rho}_{\alpha_i}$, its time derivative is
computed by the Leibniz rule: the first factor follows the original measure,
whereas the logarithmic factor follows the freeze comparison measure.
The two
variations are kept separate in the derivation.
Although the variables in $H_{\alpha_j}$ are frozen in the dynamics, they remain random components in the full-space averaging measure. Consequently, the rate of information flow can be written as
\begin{equation}
    T_{\alpha_j \to \alpha_i}(t)
    =\left.
    \frac{\partial S_{\alpha_i}(\tau)}{\partial\tau}
    -\frac{\partial \widetilde{S}_{\alpha_i}(\tau)}{\partial\tau}
    \right|_{\tau=0}.
\end{equation}

\begin{theorem}[Information flow for infinite-dimensional measure evolutions]
    \label{thm:info_flow_general}
    Fix \(t\in[0,T]\), and let \(H_{\alpha_i}\) and \(H_{\alpha_j}\) be
    finite-dimensional orthogonal subspaces of \(H\). Suppose the original
    and frozen measures admit the density representations used in
    \eqref{eq:marginal_density} and
    \eqref{eq:frozen_entropy_functional}, agree at the initial time as stated
    above, and obey \eqref{eq:frozen_density_evolution} weakly at
    \(\tau=0\). If
    Assumption~\ref{assump:entropy_wellposed} holds, then
    \begin{equation}
        \label{eq:info_flow_subspace}
        T_{\alpha_j \to \alpha_i}(t)
        =
        \int_V
        \mu_{\alpha_j}^{\alpha_i}
        (dv_{\alpha_j};v_{\alpha_i})
        \left[
        \bigl({}^{\excl{v_{\alpha_j}}}\!\mathcal L\bigr)^*
        \mu_{\excl{\alpha_j}}
        \right](dv_{\excl{\alpha_j}};v_{\alpha_j}).
    \end{equation}
    For deterministic dynamics, the required original and frozen system
    transport statements follow from Assumptions~\ref{assump:mu_diff}--
    \ref{assump:div_bound}, Assumption~\ref{assump:frozen_structure},
    Theorem~\ref{thm:Liouville_infinite}, and
    Proposition~\ref{prop:frozen_liouville_hypotheses}.
\end{theorem}

\begin{proof}
    The \(H_{\alpha_i}\)-marginal at $\tau=0$ has density
    \begin{equation}
        \label{eq:initial_target_variation}
        \left.\partial_\tau
        \widetilde{\rho}_{\alpha_i}
        (v_{\alpha_i},\tau)\right|_{\tau=0}
        =
        \int_{K_{\alpha_i\alpha_j}}
        \left[
        \bigl({}^{\excl{v_{\alpha_j}}}\!\mathcal L\bigr)^*_{
        \nu_{\excl{\alpha_j}}}
        \rho_{\excl{\alpha_j}}
        \right](v_{\alpha_i}+w)\,
        \nu_{\excl{\alpha_j}}^{\alpha_i}
        (dw;v_{\alpha_i}).
    \end{equation}

    Differentiate the original entropy $S_{\alpha_i}$ at $\tau=0$. The term
    produced by differentiating its marginal density vanishes because
    \begin{equation*}
        \left.
        \int_V
        \frac{\partial_\tau\rho_{\alpha_i}(v,\tau)}
        {\rho_{\alpha_i}(v,\tau)}
        \rho(v,t+\tau)\,d\nu(v)
        \right|_{\tau=0}
        =
        \left.
        \int_{H_{\alpha_i}}
        \partial_\tau\rho_{\alpha_i}(y,\tau)
        \,d\nu_{\alpha_i}(y)
        \right|_{\tau=0}
        =0.
    \end{equation*}
    Hence
    \begin{equation}
        \left.\partial_\tau S_{\alpha_i}(\tau)\right|_{\tau=0}
        =
        -\int_V
        \left.\partial_\tau\rho(v,t+\tau)\right|_{\tau=0}
        \log\rho_{\alpha_i}(v)\,d\nu(v).
    \end{equation}

    Applying the same Leibniz rule to the frozen pseudo-entropy and
    using
    \(\widetilde{\rho}_{\alpha_i}(\cdot,0)
    =\rho_{\alpha_i}\) gives
    \begin{equation}
        \left.\partial_\tau
        \widetilde S_{\alpha_i}(\tau)\right|_{\tau=0}
        =
        -\int_V
        \left.\partial_\tau\rho(v,t+\tau)\right|_{\tau=0}
        \log\rho_{\alpha_i}(v)\,d\nu(v)
        \\
        -
        \int_V
        \rho(v,t)\,
        \frac{
        \left.\partial_\tau
        \widetilde{\rho}_{\alpha_i}(v,\tau)\right|_{\tau=0}}
        {\rho_{\alpha_i}(v)}
        \,d\nu(v).
    \end{equation}
    Therefore
    \begin{align}
        T_{\alpha_j\to\alpha_i}(t)
        &=
        \int_V
        \rho(v,t)\,
        \frac{
        \left.\partial_\tau
        \widetilde{\rho}_{\alpha_i}(v,\tau)\right|_{\tau=0}}
        {\rho_{\alpha_i}(v)}
        \,d\nu(v)\notag\\
        &=
        \int_{H_{\alpha_i}\oplus H_{\alpha_j}}
        \rho_{\alpha_j\mid\alpha_i}(v)
        \left.\partial_\tau
        \widetilde{\rho}_{\alpha_i}
        (v_{\alpha_i},\tau)\right|_{\tau=0}
        d\nu_{\alpha_i\alpha_j}(v).
        \label{eq:info_flow_initial_density}
    \end{align}

    Substitution of  \eqref{eq:initial_target_variation} for \(\left.\partial_\tau\widetilde{\rho}_{\alpha_i}(v,\tau)\right|_{\tau=0}\) then gives
    \begin{equation}
        \label{eq:intrinsic_frozen_contraction_density}
        T_{\alpha_j\to\alpha_i}(t)
        =
        \int_V\rho_{\alpha_j\mid\alpha_i}(v)
        \Bigg[
        \int_{K_{\alpha_i\alpha_j}}
        \left[
        \bigl({}^{\excl{v_{\alpha_j}}}\!\mathcal L\bigr)^*_{
        \nu_{\excl{\alpha_j}}}
        \rho_{\excl{\alpha_j}}
        \right](v_{\alpha_i}+w)
        {}\times\nu_{\excl{\alpha_j}}^{\alpha_i}
        (dw;v_{\alpha_i})
        \Bigg]d\nu(v).
    \end{equation}
    The outer integral in
    \eqref{eq:intrinsic_frozen_contraction_density} only depends on the
    \((\alpha_i,\alpha_j)\)-components. Disintegrate the corresponding
    reference marginal and the complement reference
    over \(H_{\alpha_i}\) as
    \begin{align*}
        \nu_{\alpha_i\alpha_j}(dv_{\alpha_i},dv_{\alpha_j})
        &=
        \nu_{\alpha_j}^{\alpha_i}
        (dv_{\alpha_j};v_{\alpha_i})\,
        \nu_{\alpha_i}(dv_{\alpha_i}),\\
        \nu_{\excl{\alpha_j}}(dv_{\excl{\alpha_j}})
        &=
        \nu_{\excl{\alpha_j}}^{\alpha_i}
        (dw;v_{\alpha_i})\,\nu_{\alpha_i}(dv_{\alpha_i}),
        \qquad v_{\excl{\alpha_j}}=v_{\alpha_i}+w.
    \end{align*}
    Since
    \(K_{\alpha_i\alpha_j}\oplus H_{\alpha_i}=K_{\alpha_j}\),
    these disintegrations give
        \begin{align*}
        T_{\alpha_j\to\alpha_i}(t)
        &=\int_{K_{\alpha_j}}\int_{H_{\alpha_j}}
        \rho_{\alpha_j\mid\alpha_i}
        (\pi_{\alpha_i}v_{\excl{\alpha_j}},v_{\alpha_j},t)
        \left[
        \bigl({}^{\excl{v_{\alpha_j}}}\!\mathcal L\bigr)^*_{
        \nu_{\excl{\alpha_j}}}
        \rho_{\excl{\alpha_j}}
        \right](v_{\excl{\alpha_j}})\cdot
        \nu_{\alpha_j}^{\alpha_i}
        (dv_{\alpha_j};
        \pi_{\alpha_i}v_{\excl{\alpha_j}})\,
        \nu_{\excl{\alpha_j}}(dv_{\excl{\alpha_j}})\\
        &=\int_V
        \mu_{\alpha_j}^{\alpha_i}
        (dv_{\alpha_j};v_{\alpha_i})\,
        \left[
        \bigl({}^{\excl{v_{\alpha_j}}}\!\mathcal L\bigr)^*
        \mu_{\excl{\alpha_j}}
        \right](dv_{\excl{\alpha_j}};v_{\alpha_j}).
    \end{align*}
    This proves \eqref{eq:info_flow_subspace}.
\end{proof}
In \eqref{eq:info_flow_subspace}, the notation
\(\bigl({}^{\excl{v_{\alpha_j}}}\!\mathcal L\bigr)^*
\mu_{\excl{\alpha_j}}\) refers to the measure-valued adjoint characterized
by Definition~\ref{def:freeze_operation}, in the sense of
Definition~\ref{def:measure_adjoint}. The displayed integral is a
contraction of two parameterized measures. The semicolon in
\((dv_{\excl{\alpha_j}};v_{\alpha_j})\) records the parameter of this
parameterized signed measure and does not denote conditioning. The conditional
source distribution
depends on \(v_{\excl{\alpha_j}}\) only through
\(v_{\alpha_i}=\pi_{\alpha_i}v_{\excl{\alpha_j}}\), while the adjoint measure
is selected by the integration variable \(v_{\alpha_j}\) through the
freeze operation.

Equation~\eqref{eq:info_flow_subspace} is intrinsic. If \(\nu\) and
\(\bar\nu\) are two admissible reference measures for the same original and
frozen measures, their Radon--Nikodym factors produce different density
representations but the same two original measures in the contraction.
Consequently, the information-flow value is independent of the
reference measure, which may be selected solely for analytical convenience
at each initial time $t$.

\begin{corollary}[Density representation under a product reference]
    \label{cor:info_flow_observable}
    Under the hypotheses of Theorem~\ref{thm:info_flow_general}, suppose
    additionally that
    \(\nu=\nu_{\alpha_j}\otimes\nu_{\excl{\alpha_j}}\) and that, for
    \(\nu_{\alpha_j}\)-a.e.\ \(v_{\alpha_j}\), the section
    \(z\mapsto\rho_{\alpha_j\mid\alpha_i}(v_{\alpha_j}+z)\) belongs to
    \(D({}^{\excl{v_{\alpha_j}}}\!\mathcal L)\). Suppose also that
    \(\rho_{\excl{\alpha_j}}\,
    {}^{\excl{v_{\alpha_j}}}\!\mathcal L
    \rho_{\alpha_j\mid\alpha_i}\in L^1(\nu)\). Then
    \begin{equation}
        \label{eq:info_flow_observable}
        \begin{aligned}
        T_{\alpha_j \to \alpha_i}(t)
        &=
        \int_V
        \rho_{\excl{\alpha_j}}(v)\,
        {}^{\excl{v_{\alpha_j}}}\!\mathcal L
        \rho_{\alpha_j\mid\alpha_i}(v)\,d\nu(v)\\
        &\rev{=
        \int_V
        \rho_{\excl{\alpha_j}}(v)
        \left\langle
        D_{\excl{\alpha_j}}\rho_{\alpha_j\mid\alpha_i}(v),
        {}^{\excl{v_{\alpha_j}}}\!A(v)
        \right\rangle_{H_{\excl{\alpha_j}}}\,d\nu(v)
        =:T_{\alpha_j\to\alpha_i}^{(A)}(t).}
        \end{aligned}
    \end{equation}
    \rev{Thus, for deterministic dynamics, the information flow consists solely of the drift contribution \(T^{(A)}\).}
\begin{revblock}
In the scalar finite-dimensional specialization
\(V=H=\mathbb{R}^n\), \(\alpha_i=\{i\}\), \(\alpha_j=\{j\}\),
and \(\nu(dx)=dx\), the conditional density
\(\rho_{j\mid i}\) depends on the complement coordinates only through
\(x_i\). Hence
\begin{equation*}
    \left\langle
        D_{\excl j}\rho_{j\mid i},
        {}^{\excl x_j}\!A
    \right\rangle_{\mathbb{R}^{n-1}}
    =
    A_i\,\partial_{x_i}\rho_{j\mid i},
\end{equation*}
and the drift contribution becomes
\[
    T_{j\to i}^{(A)}
    =
    \int_{\mathbb{R}^n}
    A_i\rho_{\excl j}\,
    \partial_{x_i}\rho_{j\mid i}\,dx,
\]
which is exactly the drift term in Section~\ref{subsec:infoFlowAndCausality}.
\end{revblock}
\end{corollary}
\begin{proof}
    The product structure identifies the full-space contraction with the
    iterated pairing over \(v_{\alpha_j}\) and \(K_{\alpha_j}\). For each
    frozen parameter, adjoint duality gives
    \[
        \int_{K_{\alpha_j}}\rho_{\alpha_j\mid\alpha_i}\,
        d\!\left[
        \bigl({}^{\excl{v_{\alpha_j}}}\!\mathcal L\bigr)^*
        \mu_{\excl{\alpha_j}}\right]
        =
        \int_{K_{\alpha_j}}\rho_{\excl{\alpha_j}}\,
        {}^{\excl{v_{\alpha_j}}}\!\mathcal L
        \rho_{\alpha_j\mid\alpha_i}\,d\nu_{\excl{\alpha_j}}.
    \]
    Integrating with respect to the frozen parameter and applying Fubini's theorem
    yields \eqref{eq:info_flow_observable}.
\end{proof}

\begin{theorem}[Principle of nil causality]
    \label{thm:nil_causality}
    Under the hypotheses of Theorem~\ref{thm:info_flow_general}, suppose the
    \(H_{\alpha_i}\)-marginal of
    \(\bigl({}^{\excl{v_{\alpha_j}}}\!\mathcal L\bigr)^*
    \mu_{\excl{\alpha_j}}\) is independent of the frozen parameter.
    Then \(T_{\alpha_j\to\alpha_i}(t)=0\).
\end{theorem}
\begin{proof}
    For brevity, write
    \[
        \sigma^{v_{\alpha_j}}
        :=
        \bigl({}^{\excl{v_{\alpha_j}}}\!\mathcal L\bigr)^*
        \mu_{\excl{\alpha_j}},
        \qquad
        \sigma_{\alpha_i}^{v_{\alpha_j}}
        :=(\pi_{\alpha_i})_\#\sigma^{v_{\alpha_j}}.
    \]
    The contraction in Theorem~\ref{thm:info_flow_general} is therefore
    \[
        T_{\alpha_j\to\alpha_i}(t)
        =\int_{H_{\alpha_i}}\int_{H_{\alpha_j}}
        \mu_{\alpha_j}^{\alpha_i}
        (dv_{\alpha_j};v_{\alpha_i})\,
        \sigma_{\alpha_i}^{v_{\alpha_j}}(dv_{\alpha_i}).
    \]
    By the hypothesis, this marginal is independent of
    \(v_{\alpha_j}\), so it can be denoted simply by
    \(\sigma_{\alpha_i}\). The conditional source distribution has unit mass and
    hence
    \[
        T_{\alpha_j\to\alpha_i}(t)
        =\sigma_{\alpha_i}(H_{\alpha_i})
        =\sigma^{v_{\alpha_j}}(K_{\alpha_j})
        =\int_{K_{\alpha_j}}
        {}^{\excl{v_{\alpha_j}}}\!\mathcal L\mathbf{1}\,
        \mu_{\excl{\alpha_j}}(dz)
        =0.
    \]
\end{proof}

\begin{remark}
    \label{rem:nil_causality}
    Principle of nil causality\cite{Liang2016} is what makes the information flow a notion of causal
    influence rather than a measure of statistical dependence: the source may
    be arbitrarily correlated with the target, yet if it does not enter the
    target dynamics, the information flow vanishes.
    Theorem~\ref{thm:nil_causality} shows that the present generalization
    preserves this principle: it holds for arbitrary finite-dimensional
    source and target subspaces of an infinite-dimensional state space, at
    the intrinsic measure level, independently of the reference measure used
    in a density representation.
\end{remark}

\subsection{Extension to the stochastic case}

Consider the stochastic evolution \eqref{eq:spde} with tangent-space
valued diffusion coefficient, \(B(x)\in L_2(H,H)\) viewed as
\(V\)-valued through the embedding \(H\hookrightarrow V\), and write
\(Q(x):=B(x)B(x)^*\) for the resulting nonnegative trace-class
covariance operator on \(H\), where \(B(x)^*:H\to H\) denotes the
Hilbert-space adjoint of \(B(x)\). Its cylindrical Kolmogorov generator is
\begin{equation}
    \label{eq:stochastic_generator}
    \widehat{\mathcal{L}\mkern-0mu}F(x)
    :=
    \langle A(x),DF(x)\rangle_H
    +\frac12\operatorname{Tr}_H\!\left(Q(x)D^2F(x)\right).
\end{equation}
In the notation, the hat distinguishes the stochastic generator from the
Liouville generator used in Section~\ref{sec:infiniteLiouville}.

\begin{theorem}[Weak probability-flow representation of stochastic evolution]
    \label{thm:sde-ode}
    Consider the stochastic system \eqref{eq:spde} with a
    solution \(X_t\) and distribution \(\mu_t\). Fix an orthonormal
    basis \(\{e_n\}_{n\geq1}\) of \(H\). Assume
    \(Qe_n\in\operatorname{dom}(\delta_{\mu_t})\) for every \(n\) and every
    \(t\in[0,T]\), and suppose
    \begin{equation}
        \label{eq:divergence_series}
        \delta_{\mu_t}Q
        :=
        \sum_{n=1}^{\infty}
        e_n\,\delta_{\mu_t}(Qe_n)
    \end{equation}
    converges in \(L^1(\mu_t;H)\). Assume also that, for every
    \(F\in\mathcal{F}C_b^\infty(V)\), the partial trace sum
    \(
        \sum_{n=1}^N
        \langle D^2F\,e_n,Qe_n\rangle_H
    \)
    converges to \(\operatorname{Tr}_H(QD^2F)\) in \(L^1(\mu_t)\). Define the
    probability-flow drift by
    \begin{equation}
        \label{eq:probability_flow_drift}
        \widehat{A}_t
        :=
        A-\frac12\delta_{\mu_t}Q.
    \end{equation}
    Then, for every \(F\in\mathcal{F}C_b^\infty(V)\), the
    stochastic measure has the weak probability-flow representation
    \begin{equation}
        \label{eq:probability_flow_adjoint}
        \frac{d}{dt}\int_VF\,d\mu_t
        =
        \int_V\widehat{\mathcal{L}\mkern-0mu}F\,d\mu_t
        =
        \int_V\langle \widehat{A}_t,DF\rangle_H\,d\mu_t.
    \end{equation}
\end{theorem}
\begin{proof}
    For \(F\in\mathcal{F}C_b^\infty(V)\), the It\^o--Kolmogorov identity gives
    \[
        \frac{d}{dt}\int_VF\,d\mu_t
        =
        \int_V\widehat{\mathcal{L}\mkern-0mu}F\,d\mu_t.
    \]
    The divergence definition applied termwise to
    \(\psi_n=\langle DF,e_n\rangle_H\) and \(Qe_n\), followed by the
    \(L^1(\mu_t;H)\)-limit in \eqref{eq:divergence_series}, yields
    \[
        \int_V\operatorname{Tr}_H(QD^2F)\,d\mu_t
        =
        -\int_V\langle DF,\delta_{\mu_t}Q\rangle_H\,d\mu_t.
    \]
    Therefore
    \[
        \int_V\widehat{\mathcal{L}\mkern-0mu}F\,d\mu_t
        =
        \int_V\langle \widehat{A}_t,DF\rangle_H\,d\mu_t,
    \]
    which is \eqref{eq:probability_flow_adjoint}.
\end{proof}

The same transformation extends coefficientwise to the stochastic setting:
for a fixed frozen parameter,
\begin{align*}
    {}^{\excl{v_{\alpha_j}}}\!B(z)
    &:=
    \pi_{\excl{\alpha_j}}B(v_{\alpha_j}+z),\\
    {}^{\excl{v_{\alpha_j}}}\!Q(z)
    &:=
    {}^{\excl{v_{\alpha_j}}}\!B(z)
    \bigl({}^{\excl{v_{\alpha_j}}}\!B(z)\bigr)^*=
    \pi_{\excl{\alpha_j}}Q(v_{\alpha_j}+z)
    \pi_{\excl{\alpha_j}}^*.
\end{align*}
Substitution into \eqref{eq:stochastic_generator} then induces the following
generator on \(K_{\alpha_j}\):
\begin{equation}
    \label{eq:frozen_stochastic_generator}
    {}^{\excl{v_{\alpha_j}}}\widehat{\mathcal{L}\mkern-0mu}\varphi
    =
    \bigl\langle
    {}^{\excl{v_{\alpha_j}}}\!A,
    D_{\excl{\alpha_j}}\varphi
    \bigr\rangle_{H_{\excl{\alpha_j}}}
    +\frac12\operatorname{Tr}_{H_{\excl{\alpha_j}}}\!\left(
    {}^{\excl{v_{\alpha_j}}}\!Q
    D_{\excl{\alpha_j}}^2\varphi
    \right).
\end{equation}
At the initial time $t$, define
\[
    \widehat{{}^{\excl{v_{\alpha_j}}}\!A}_t
    :=
    {}^{\excl{v_{\alpha_j}}}\!A
    -\frac12
    \delta_{\mu_{\excl{\alpha_j}}}
    {}^{\excl{v_{\alpha_j}}}\!Q.
\]
When, for \(\mu_{\alpha_j}\)-a.e.\ frozen parameter, the
hypotheses of Theorem~\ref{thm:sde-ode} also hold on \(K_{\alpha_j}\) with
the measure \(\mu_{\excl{\alpha_j}}\) at the initial time,
Theorem~\ref{thm:sde-ode} gives the frozen probability-flow
identity
\begin{equation}
    \label{eq:frozen_probability_flow_adjoint}
    \int_{K_{\alpha_j}}
    {}^{\excl{v_{\alpha_j}}}\widehat{\mathcal{L}\mkern-0mu}\varphi\,
    d\mu_{\excl{\alpha_j}}
    =
    \int_{K_{\alpha_j}}
    \bigl\langle
    \widehat{{}^{\excl{v_{\alpha_j}}}\!A}_t,
    D_{\excl{\alpha_j}}\varphi
    \bigr\rangle_{H_{\excl{\alpha_j}}}\,
    d\mu_{\excl{\alpha_j}}.
\end{equation}

\begin{corollary}[Information flow for the stochastic case]
    \label{cor:info_flow_stochastic}
    Consider the stochastic system \eqref{eq:spde} with a
    solution \(X_t\) and distribution \(\mu_t\). Assume:
    \begin{enumerate}[label=(\roman*)]
        \item the hypotheses of Theorem~\ref{thm:sde-ode} hold for the
        original system \eqref{eq:spde};
        \item the frozen probability-flow identity
        \eqref{eq:frozen_probability_flow_adjoint} holds for
        \(\mu_{\alpha_j}\)-a.e.\ frozen parameter;
        \item the probability-flow drift \(\widehat A_t\) satisfies
        Assumptions~\ref{assump:mu_diff}--\ref{assump:div_bound} in place
        of \(A\), and the frozen probability-flow fields
        \(\widehat{{}^{\excl{v_{\alpha_j}}}\!A}_t\) satisfy
        Assumption~\ref{assump:frozen_structure};
        \item Assumption~\ref{assump:entropy_wellposed} holds.
    \end{enumerate}
    Then, at time \(t\),
    \begin{equation}
        \label{eq:info_flow_stochastic_weak}
        T_{\alpha_j\to\alpha_i}(t)
        =
        \int_V
        \mu_{\alpha_j}^{\alpha_i}
        (dv_{\alpha_j};v_{\alpha_i})
        \left[
        \bigl({}^{\excl{v_{\alpha_j}}}
        \widehat{\mathcal{L}\mkern-0mu}\bigr)^*
        \mu_{\excl{\alpha_j}}
        \right](dv_{\excl{\alpha_j}};v_{\alpha_j}).
    \end{equation}
\end{corollary}
\begin{proof}
    By (i) and (ii), the original and frozen measure evolutions
    have the weak probability-flow representations
    \eqref{eq:probability_flow_adjoint} and
    \eqref{eq:frozen_probability_flow_adjoint}. By (iii) and (iv),
    Theorem~\ref{thm:info_flow_general} applies to these
    probability-flow evolutions, with
    \({}^{\excl{v_{\alpha_j}}}\widehat{\mathcal{L}\mkern-0mu}\) in
    place of the frozen generator. The resulting contraction is
    \eqref{eq:info_flow_stochastic_weak}.
\end{proof}

\begin{revblock}
Under the additional product-reference, domain, and integrability assumptions of Corollary~\ref{cor:info_flow_observable}, applied with \({}^{\excl{v_{\alpha_j}}}\widehat{\mathcal L\mkern-0mu}\) in place of \({}^{\excl{v_{\alpha_j}}}\!\mathcal L\), adjoint duality makes the drift and diffusion contributions explicit:
\begin{equation}
    \label{eq:info_flow_stochastic_AB}
    \begin{aligned}
        T_{\alpha_j\to\alpha_i}(t)
        &=T_{\alpha_j\to\alpha_i}^{(A)}(t)
        +T_{\alpha_j\to\alpha_i}^{(B)}(t),\\
        T_{\alpha_j\to\alpha_i}^{(A)}(t)
        &:=\int_V\rho_{\excl{\alpha_j}}(v)
        \left\langle
        D_{\excl{\alpha_j}}\rho_{\alpha_j\mid\alpha_i}(v),
        {}^{\excl{v_{\alpha_j}}}\!A(v)
        \right\rangle_{H_{\excl{\alpha_j}}}\,d\nu(v),\\
        T_{\alpha_j\to\alpha_i}^{(B)}(t)
        &:=\frac12\int_V\rho_{\excl{\alpha_j}}(v)
        \operatorname{Tr}_{H_{\excl{\alpha_j}}}\!\left(
        {}^{\excl{v_{\alpha_j}}}\!Q(v)\,
        D_{\excl{\alpha_j}}^2\rho_{\alpha_j\mid\alpha_i}(v)
        \right)d\nu(v),
    \end{aligned}
\end{equation}
where \(Q=BB^*\). The drift term is exactly the deterministic contribution in \eqref{eq:info_flow_observable}; the diffusion term is the additional stochastic contribution. In particular, \(B\equiv0\) gives \(Q\equiv0\) and \(T^{(B)}=0\), so \eqref{eq:info_flow_stochastic_AB} reduces rigorously to the deterministic formula. These two terms are the infinite-dimensional counterparts, respectively, of the drift and diffusion terms in the finite-dimensional decomposition of Section~\ref{subsec:infoFlowAndCausality}.
\end{revblock}

The nil-causality principle holds equally here, since the stochastic information flow vanishes
whenever the \(H_{\alpha_i}\)-marginal of
\(\bigl({}^{\excl{v_{\alpha_j}}}
\widehat{\mathcal{L}\mkern-0mu}\bigr)^*
\mu_{\excl{\alpha_j}}\) is independent of the frozen parameter.

\begin{corollary}[Finite-dimensional additive-noise representation]
    \label{cor:finite_stochastic_recovery}
    Let \(V=H=\mathbb R^n\), then
    \[
        T_{2\to1}(t)
        =
        \int_{\mathbb R^n}\rho_{\excl{2}}(x,t)
        \left(
        A_1(x)\frac{\partial\rho_{2\mid1}}{\partial x_1}
        +\frac12Q_{11}
        \frac{\partial^2\rho_{2\mid1}}{\partial x_1^2}
        \right)dx.
    \]
\end{corollary}
\begin{proof}
    Use Lebesgue measure  in the proof of Theorem~\ref{thm:info_flow_general}. Adjoint duality for
    \({}^{\excl{x_2}}\widehat{\mathcal{L}\mkern-0mu}\) and integration over the
    remaining coordinates remove the derivative terms that do not act on
    \(x_1\), yielding the displayed Liang formula\cite{Liang2016}.
\end{proof}

%% file: sections/main3.tex
\section{Information Flow in Linear Gaussian Systems}
\label{sec:main3}

This section evaluates information-flow for a
linear system with additive noise. The analysis here is straightforward: it uses the explicit Gaussian
structure of the measure rather than the hypothesis class of
Sections~\ref{sec:infiniteLiouville} and~\ref{sec:main2}.  In particular,
the exponential divergence bounds of the general route are neither
assumed nor needed.

Consider
\begin{equation}
    \label{eq:linear_gaussian_system}
    dX_t=AX_t\,dt+B\,dW_t,
    \qquad Q:=BB^*.
\end{equation}
Fix an initial time \(t\) and suppose
\[
    \mu_t=\mathcal N(m,\Sigma).
\]
Let \(H_{\alpha_1}\) and \(H_{\alpha_2}\) be orthogonal finite-dimensional
subspaces of \(H\), with \(H_{\alpha_2}\subset\operatorname{dom}(A)\), and
write
\[
    A_{\alpha_r\alpha_s}
    :=\pi_{\alpha_r}A|_{H_{\alpha_s}},
    \qquad
    \Sigma_{\alpha_r\alpha_s}
    :=\pi_{\alpha_r}\Sigma\pi_{\alpha_s}^*.
\]

Assume that \(\Sigma_{\alpha_1\alpha_1}\) is nondegenerate and
\(\mathbb E\|\pi_{\alpha_1}AX_t\|^2<\infty\).

The Gaussian measure \(\mu_t\) gives
\begin{align}
    C
    &:=\Sigma_{\alpha_2\alpha_1}
      \Sigma_{\alpha_1\alpha_1}^{-1},
      \label{eq:gaussian_regression_matrix}\\
    S
    &:=\Sigma_{\alpha_2\alpha_2}
      -\Sigma_{\alpha_2\alpha_1}
       \Sigma_{\alpha_1\alpha_1}^{-1}
       \Sigma_{\alpha_1\alpha_2},
       \label{eq:gaussian_conditional_covariance}
\end{align}
which we assume positive definite.  The conditional distribution of the
source block given the target block is then
\begin{equation}
    \label{eq:gaussian_conditional}
    \mu_{\alpha_2}^{\alpha_1}
    (\cdot\mid v_{\alpha_1})
    =
    \mathcal N\!\left(
        m_{\alpha_2}
        +C(v_{\alpha_1}-m_{\alpha_1}),\,S
    \right).
\end{equation}
When a density representation is useful, let
\(\rho_{\alpha_2\mid\alpha_1}\) denote this conditional distribution's Lebesgue
density.  Any nondegenerate finite-dimensional product Gaussian may be
used as a dominating measure; changing that
    measure does not change the measure contraction in
    \eqref{eq:info_flow_subspace}.

\begin{theorem}[Linear Gaussian trace formula]
    \label{thm:linear_trace_formula}
    Under the preceding assumptions, the measure-valued information flow
    from \(H_{\alpha_2}\) to \(H_{\alpha_1}\) has the finite-dimensional
    density representation
    \begin{equation}
        \label{eq:gaussian_density_pairing}
        T_{\alpha_2\to\alpha_1}(t)
        =
        \int_{H_{\alpha_1}\oplus H_{\alpha_2}}
        \left\langle
            A_{\alpha_1\alpha_2}v_{\alpha_2},
            D_{\alpha_1}\log
            \rho_{\alpha_2\mid\alpha_1}
        \right\rangle_{H_{\alpha_1}}
        d\mu_{\alpha_1\alpha_2},
    \end{equation}
    and evaluates to
    \begin{equation}
        \label{eq:linear_trace_formula}
        T_{\alpha_2\to\alpha_1}(t)
        =
        \operatorname{Tr}\!\left(
            A_{\alpha_1\alpha_2}
            \Sigma_{\alpha_2\alpha_1}
            \Sigma_{\alpha_1\alpha_1}^{-1}
        \right).
    \end{equation}
    The constant diffusion term has zero contribution after the source
    marginalization.
\end{theorem}
\begin{proof}
    In this linear Gaussian setting the freeze-comparison
    evolution is explicit. The transformed field
    \({}^{\excl{v_{\alpha_2}}}\!A(z)
    =\pi_{\excl{\alpha_2}}A(v_{\alpha_2}+z)\) is affine, so the
    freeze-comparison evolution started from
    \(\mu_{\excl{\alpha_2}}\) is Gaussian and jointly measurable in the
    frozen parameter and \(\tau\). Its projection onto the
    finite-dimensional space \(H_{\alpha_1}\) has differentiable mean and
    covariance; since \(\Sigma_{\alpha_1\alpha_1}>0\) at \(\tau=0\), the
    marginal covariance remains nondegenerate on a sufficiently short
    evolution interval. Differentiating the ordinary finite-dimensional
    Gaussian density gives a polynomial-times-Gaussian density for the
    initial-time \(H_{\alpha_1}\)-marginal variation, which is absolutely
    continuous with respect to \(\mu_{\alpha_1}\); its coefficients depend
    at most affinely on \(v_{\alpha_2}\), so measurability, integrability
    against \(\mu_{\alpha_2}^{\alpha_1}\), and all interchanges below
    follow from finite Gaussian moments. Hence the contraction in
    \eqref{eq:info_flow_subspace} is well-defined in this setting, and no
    infinite-dimensional Lebesgue or Gaussian density is invoked.

    The derivation of \eqref{eq:info_flow_initial_density} uses only this
    initial-time variation of the frozen \(H_{\alpha_1}\)-marginal;
    choose Lebesgue coordinates on the two displayed finite-dimensional
    blocks. The component of
    the frozen drift on \(H_{\alpha_1}\) that is independent
    of \(v_{\alpha_2}\) is paired with
    \(D_{\alpha_1}\rho_{\alpha_2\mid\alpha_1}\).  Its
    integral over the conditional source distribution is
    \[
        D_{\alpha_1}\int_{H_{\alpha_2}}
        \rho_{\alpha_2\mid\alpha_1}
        (v_{\alpha_2}\mid v_{\alpha_1})\,dv_{\alpha_2}
        =D_{\alpha_1}1=0,
    \]
    where the interchange is justified by the Gaussian integrability
    above.  The only remaining
    drift component is \(A_{\alpha_1\alpha_2}v_{\alpha_2}\), and since
    \(D_{\alpha_1}\rho=\rho D_{\alpha_1}\log\rho\), this gives
    \eqref{eq:gaussian_density_pairing}.  For additive noise, every
    second-order term is a constant coefficient multiplying a derivative
    in the \(H_{\alpha_1}\) variables, and its integral over the source block is
    \[
        D_{\alpha_1}^2\int_{H_{\alpha_2}}
        \rho_{\alpha_2\mid\alpha_1}
        (v_{\alpha_2}\mid v_{\alpha_1})\,dv_{\alpha_2}=0,
    \]
    so the constant diffusion term vanishes directly by normalization of
    the conditional source density.

    For the evaluation, set
    \[
        R_{\alpha_2\mid\alpha_1}
        :=
        v_{\alpha_2}-m_{\alpha_2}
        -C(v_{\alpha_1}-m_{\alpha_1}),
    \]
    which under the conditional distribution
    \eqref{eq:gaussian_conditional} has mean zero and covariance
    \(S\).  Differentiating the Gaussian conditional density gives
    \begin{equation}
        \label{eq:gaussian_conditional_score}
        D_{\alpha_1}\log
        \rho_{\alpha_2\mid\alpha_1}
        =
        C^*S^{-1}R_{\alpha_2\mid\alpha_1}.
    \end{equation}
    Substitute \eqref{eq:gaussian_conditional_score} into
    \eqref{eq:gaussian_density_pairing}.  The part of
    \(v_{\alpha_2}\) given by its conditional mean has zero contribution,
    while
    \[
        \mathbb E\!\left[
        R_{\alpha_2\mid\alpha_1}
        R_{\alpha_2\mid\alpha_1}^{*}
        \,\middle|\,v_{\alpha_1}\right]=S.
    \]
    Therefore
    \begin{align*}
        T_{\alpha_2\to\alpha_1}(t)
        &=\operatorname{Tr}\!\left(
            A_{\alpha_1\alpha_2}S S^{-1}C
        \right)
        =\operatorname{Tr}\!\left(
            A_{\alpha_1\alpha_2}
            \Sigma_{\alpha_2\alpha_1}
            \Sigma_{\alpha_1\alpha_1}^{-1}
        \right).
        \qedhere
    \end{align*}
\end{proof}

Only the direct source-to-target block
\(A_{\alpha_1\alpha_2}\) appears explicitly in
\eqref{eq:linear_trace_formula}. Indirect pathways may affect the
covariance blocks, but they do not enter as additional drift blocks. This
agrees with the finite-dimensional subsystem formula
\cite[Eq.~(25)]{Liang2022}, recovered when \(V\) is finite-dimensional.

%% file: sections/exp.tex
\section{Real World Application: Squall-Line Event}
\label{sec:experiments}
We now apply the above formalism to the investigation of squall line, one of the devastating mesoscale convective systems whose underlying dynamics is yet to be explored.

\begin{figure}[t]
\centering
\includegraphics[width=0.5\textwidth]{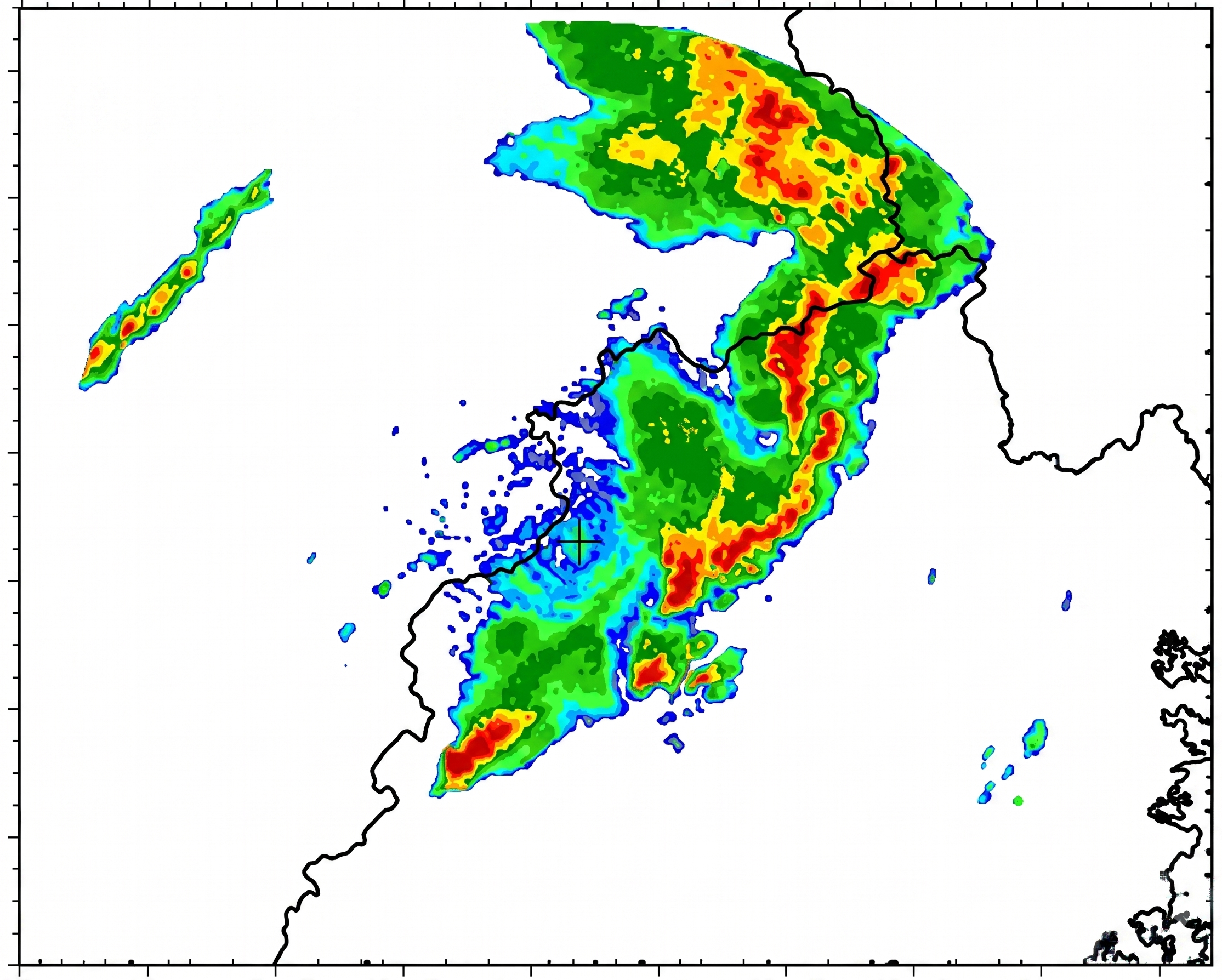}
\caption{Radar reflectivity (color shading; dBZ) 09:00 UTC on March 4,
2018, observed at the Sanming and Jianyang Stations, Fujian Province, China. The narrow band of
intense echo (orange--red) marks the leading convective line of the
mature-stage mesoscale convective system (MCS) (adapted from \cite{Guo2022}).}
\label{fig:squall_event}
\end{figure}

On March 4, 2018, a squall line event unexpectedly occurred in a province in Southwest China, and then quickly swept across the whole Southern China\cite{Guo2022}. Wind gusts reached
Beaufort force 10 or above in 20 counties and county-level cities in the Province of Jiangxi alone, the widest such coverage since complete meteorological records
began there in 1959\cite{Sheng2019}. More than 400 houses collapsed, and 14 people died during the event\cite{Zhang2019Jiangxi}.
The damaging winds were concentrated near the gust
front at the leading edge of the line (Figure~\ref{fig:squall_event}). This sharp pressure and wind
transition is a density-current head that has been described using
hydraulic-jump and compressible-flow shock-wave analogies
\cite{Guo2022}. In the following we are going to investigate the dynamical processes in the course of its evolution and rapid movement.

In general, atmospheric flows are organized over a broad range of scales. Large-scale
synoptic forcing coexists with turbulent and convective motions at smaller
scales, while mesoscale convective systems (MCSs), including squall lines,
emerge through their interaction. Classical multiscale studies describe this
interaction in terms of kinetic-energy transfer, including downscale and
upscale pathways. For the March 2018 event considered here, Guo and Liang
\cite{Guo2022} reported an energetic pathway from the large-scale
ambient-flow window (\(L\)) to the small-scale turbulent window (\(S\)) and
then to the mesoscale squall-line window (\(M\)), denoted here by
\(L\to S\to M\), at the leading edge of the system; the pathway reverses at
the trailing edge.

From a dynamical point of view, the energetics study is not enough, considering that entropy is equally of fundamental importance in physics as well as energy. In fact, entropy could be more fundamental, as in statistical physics, it controls the redistribution of energy. So, in order to shed light into the internal multiscale interaction which leads to the formation of the squall line, we need to get a hint from the entropy transfer between the scales. That is the very information flow we are dealing with in this study.

We are hence about to investigate the multiscale interactions among three scale windows, namely, the ambient flow window $L$, the mesoscale or squall line window $M$ and the small-scale turbulent window $S$, all of which are of infinite dimensionality, through evaluating the information flows among them. To our knowledge, no such study has ever been performed before. In the following we first restate the field in the Hilbert-space setting, then extract the
dominant modal coordinates used for the projected diagnostics. The dataset used is the one by Guo and Liang (2022)\cite{Guo2022}, which is available at \verb|https://doi.org/10.5281/zenodo.18446978|.

\subsection{Orthogonal Subspaces and Dominant Modal Coordinates}

Let \(\Omega\subset\mathbb R^3\) denote the three-dimensional analysis
domain, with \(z\) the vertical coordinate. At each spatial location, the
state consists of the three velocity components, temperature, and
geopotential, so it is a five-component field represented as an element of
\[
    H=L^2(\Omega;\mathbb R^{5}).
\]
The data are sampled at fourteen \(z\)-levels.

We decompose the function space by scale into three scale windows $L$ (large-scale), $M$ (mesoscale) and $S$ (small-scale) as introduced above. These windows are defined with the scale bounds greater than 280 km, 70-280 km, 25-70 km, respectively. This is achieved by applying the multiscale window transform (MWT) \cite{Liang2007}  to the horizontal fields. So we have the following decomposition:
\[
    H=H_L\oplus H_M\oplus H_S,
\]
where \(H_L\) represents the large-scale ambient flow, \(H_M\) the organized
mesoscale squall-line structure, and \(H_S\) the convective-scale motions.
The MWT supplies the orthogonal scale decomposition used in the projected
representation. Thus, the flow field is partitioned into large-, mesoscale-,
and convective-scale windows. Information flow is then diagnosed among the
dominant modes retained within each window.

Each \(H_\alpha\) is still infinite-dimensional. Let \(I_m\) denote the
sliding window centered at the sampled time \(t_m\). For each scale and each
window, we compute
the empirical covariance operator \(\Sigma_{\alpha,m}\) of the resulting
field, denoted by \(\widetilde u_{\alpha,m}(t)\), and order its
eigenpairs by decreasing eigenvalue:
\[
    \Sigma_{\alpha,m}\phi_{\alpha,k}^{(m)}
    =\lambda_{\alpha,k}^{(m)}\phi_{\alpha,k}^{(m)},
    \qquad
    \lambda_{\alpha,1}^{(m)}\geq
    \lambda_{\alpha,2}^{(m)}\geq\cdots,
    \qquad k=1,2,\ldots.
\]
The window-dependent dominant-energy subspace is
\[
    \mathcal E_{\alpha,m}^{(d_\alpha)}
    =\operatorname{span}\{
        \phi_{\alpha,1}^{(m)},\ldots,
        \phi_{\alpha,d_\alpha}^{(m)}
    \}\subset H_\alpha.
\]
Equivalently, with \(P_E\) denoting the orthogonal projection onto \(E\),
this subspace maximizes the empirical quadratic energy among all subspaces
of the same dimension:
\begin{equation*}
    \mathcal E_{\alpha,m}^{(d_\alpha)}\in
    \operatorname*{arg\,max}_{\substack{E\subset H_\alpha\\
    \dim E=d_\alpha}}
    \frac{1}{|I_m|}\sum_{t_n\in I_m}
   \|P_E\widetilde u_{\alpha,m}(t_n)\|_H^2.
\end{equation*}
Here \(|I_m|\) denotes the number of sampled states in the window.
The term ``energy'' is used in the empirical-variance sense for the field; it is distinct from the kinetic-energy transfers
discussed above. The dimensions are fixed at
\((d_L,d_M,d_S)=(4,6,8)\) in every window rather than selected by a variance
threshold. This choice keeps the regression dimension compatible with the
available temporal samples while retaining the locally dominant structures.

The window-local modal coordinates
\[
    \begin{aligned}
    \mathbf x_\alpha^{(m)}(t)
    &=(x_{\alpha,1}^{(m)}(t),\ldots,
      x_{\alpha,d_\alpha}^{(m)}(t))^\top,
    \\
   x_{\alpha,k}^{(m)}(t)
    &=\langle \widetilde u_{\alpha,m}(t),
      \phi_{\alpha,k}^{(m)}\rangle_H,
    \quad t\in I_m,
    \end{aligned}
\]
provide the finite-dimensional modal projection on which information flow is
evaluated within that window. The basis is therefore not fixed across the
event; the object of interest is the subspace spanned by the retained modes.
An orthogonal change of basis within this subspace leaves the block trace
unchanged. For each fixed window index \(m\),
Theorem~\ref{thm:linear_trace_formula} of Section~\ref{sec:main3} applies to
the resulting finite-dimensional modal system. This construction follows the
standard use of leading covariance modes to represent coherent structures in
atmospheric and other fluid flows \cite{Hannachi2007,Holmes1996}.

\subsection{Computational Realization}
From the dominant modal time series, we estimate the drift matrix and
covariance blocks of the truncated modal system by least squares on the
Euler increments, insert them into \eqref{eq:linear_trace_formula}, and
report pointwise \(99\%\) critical intervals from the Gaussian
subspace-wise test described below. These quantities are projected diagnostics of
the retained modal blocks and are not a direct numerical verification of the
full theorem on all unresolved modes. We use \(\widehat
T_{\alpha_j\to\alpha_i}\) for the resulting finite-sample estimate
of \(T_{\alpha_j\to\alpha_i}\), with
\(\alpha_i,\alpha_j\in\{L,M,S\}\).

Concretely, fix a sliding window and suppress the window label \(m\). Let
\(\mathbf{x}(t_n)\), \(t_n=n\Delta t\), denote the stacked modal coordinates
at the predictor times, and let
\(\Delta\mathbf{x}_n=\mathbf{x}(t_{n+1})-\mathbf{x}(t_n)\) be the
Euler increments, for \(n=0,\ldots,N-1\). We fit the affine drift
\(\Delta\mathbf{x}_n/\Delta t
=\mathbf b+A\mathbf{x}_n+\boldsymbol\epsilon_n\).
The least-squares estimators are
\begin{equation}
    \label{eq:ols_drift}
    \widehat A
    ={}
    \frac{1}{\Delta t}
    \Bigl({\textstyle\sum_n}
    (\Delta\mathbf{x}_n-\overline{\Delta\mathbf{x}})
    (\mathbf{x}_n-\bar{\mathbf{x}})^{\top}\Bigr)
    \Bigl({\textstyle\sum_n}
    (\mathbf{x}_n-\bar{\mathbf{x}})
    (\mathbf{x}_n-\bar{\mathbf{x}})^{\top}\Bigr)^{-1}
\end{equation}
where \(\bar{\mathbf{x}}=N^{-1}\sum_n\mathbf{x}_n\) and
\(\overline{\Delta\mathbf{x}}=N^{-1}\sum_n\Delta\mathbf{x}_n\). The intercept
removes the window-mean tendency and does not enter the off-diagonal drift
blocks used in the trace formula. The matrix
\(\widehat A_{\alpha_i\alpha_j}\) is the submatrix of \(\widehat A\) whose
rows and columns are indexed by the retained modes of
\(\mathcal E_{\alpha_i,m}^{(d_{\alpha_i})}\) and
\(\mathcal E_{\alpha_j,m}^{(d_{\alpha_j})}\), respectively. The covariance
blocks are the
sample covariances
\(C_{\alpha_i\alpha_j}
=\frac{1}{N}\sum_n
(\mathbf{x}_{\alpha_i}(t_n)-\bar{\mathbf{x}}_{\alpha_i})
(\mathbf{x}_{\alpha_j}(t_n)-\bar{\mathbf{x}}_{\alpha_j})^{\top}\).

Since one linear model is fitted to each window, \(\widehat A\) and the
resulting \(\widehat T_{\alpha_j\to\alpha_i}\) characterize the
mean
dynamics over the window rather than an instantaneous state: each estimate
is a window-averaged information flow, assigned to the window center.
Sliding the window by one sample through the event window then yields
the time series of local mean flows reported below.

Significance is assessed by a Gaussian test constructed directly on the
trace estimator, which extends the component-wise test of
\cite{Liang2014} to flows between modal blocks.

\begin{figure*}[htbp]
\centering
\includegraphics[width=\textwidth]{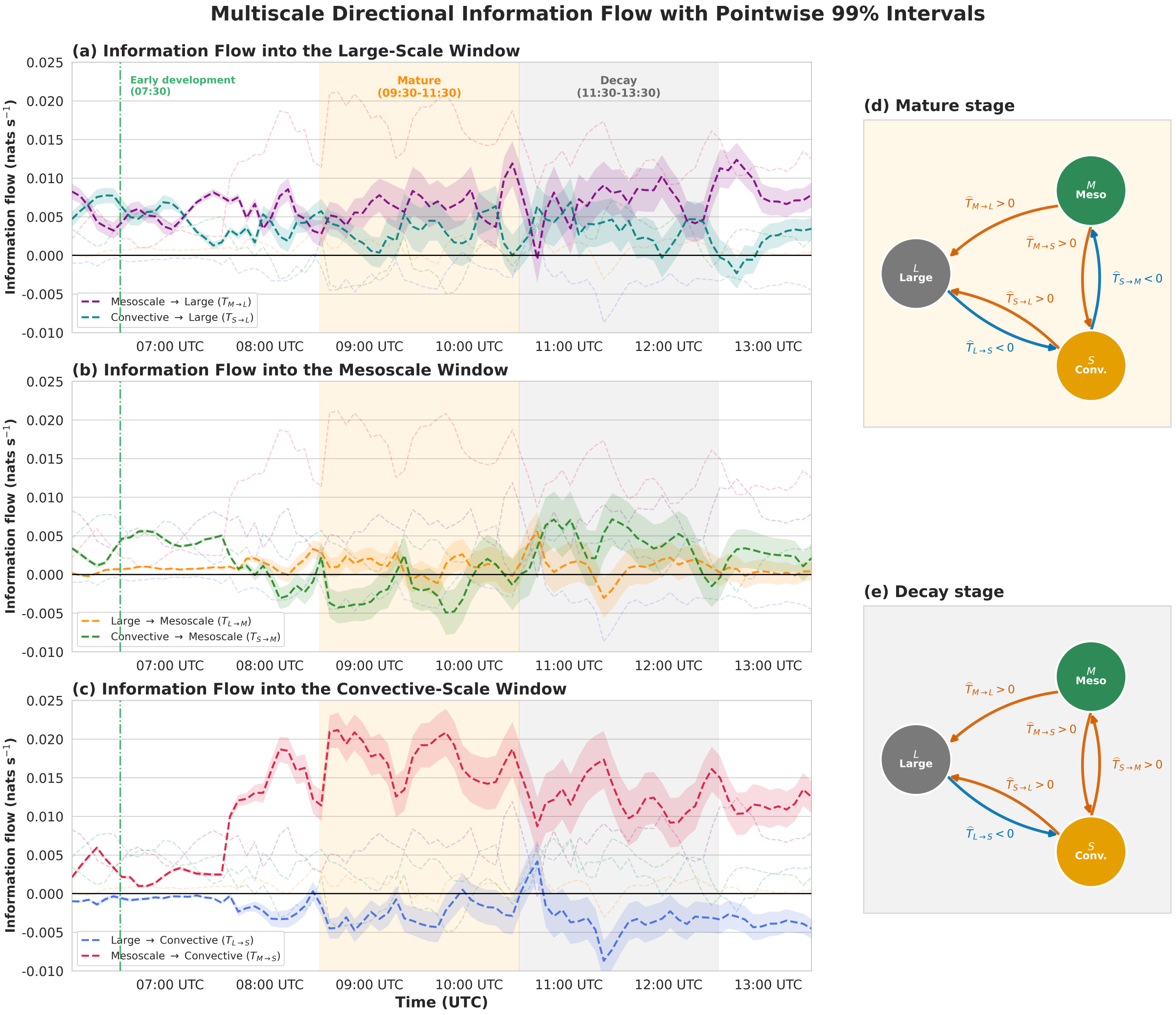}
\caption{Information flows among dominant modal coordinates extracted from
the March 2018 squall line over southern China, together with pointwise \(99\%\)
confidence intervals from the Gaussian subspace-wise test.
Panels~(a)--(c) show flows into the dominant large-, mesoscale-, and
convective-scale coordinates. The dash--dotted green line marks early
development, while the orange and gray backgrounds indicate the mature and
decay phases, respectively. Panels~(d) and~(e) summarize the phase-dominant
directed structure during mature organization and decay. Orange and blue
arrows denote positive and negative signed information flow, respectively. }
\label{fig:squall_if}
\end{figure*}

\subsection{Information Flow in Maintaining the Squall Line}

Figure~\ref{fig:squall_if} shows the time evolution of the  information flows during three lifecycle phases of the event: early
development (\(\sim07{:}30\) UTC), the mature stage
(\(09{:}30\)--\(11{:}30\) UTC), and
decay (\(11{:}30\)--\(13{:}30\) UTC). The first two roughly correspond to the leading edge, and the decay phase to the trailing edge as identified in \cite{Guo2022}.

The first observation is the one-way causality from mesoscale squall line to the large-scale ambient flow:
\(\widehat T_{L\to M}\) is not statistically distinguishable from zero at nearly all
sampled time points, from genesis through decay.
At the level of the
retained modal representation, this supports the scale-mediated formation
picture reported by \cite{Guo2022}: the convective-scale window acts as a
hub between the ambient and mesoscale blocks, rather than the ambient window
driving the mesoscale window directly. The result does not establish a
mediation identity for the full atmospheric field or a pointwise spatial
pathway. The positive \(\widehat T_{S\to L}\) and \(\widehat T_{M\to L}\)
estimates at several intervals are consistent with accompanying upscale
information feedback from organized convection to the ambient circulation
\cite{Moncrieff2004,Tao2017,Houze2018}.

The second observation is that, the largest scale window, i.e., the ambient flow window, and the smallest scale window, i.e., the turbulent convection window, are mutually causal, and their causal structure persists throughout the mature and decay phases:
 \(\widehat T_{L\to S}<0\) and \(\widehat
T_{S\to L}>0\). \rev{This bipartite network characterizes a bidirectional feedback with opposing information transfer effects between windows $L$ and $S$.} But here the bidirectional subnetwork does not lead to emergence of new structures. \(\widehat T_{L\to S}<0\) means that the ambient flow makes the system less turbulent, while
 \(\widehat T_{S\to L}>0\) means the existence of turbulence makes the system more chaotic, just as one would expect.

The most prominent interaction as identified appears between the mesoscale window and the turbulent convection window: the information flows are by far the largest compared to those between the other pairs.
Specifically, during the mature phase, there exists a bidirectional opposite-sign \(M\leftrightarrow S\) feedback cycle, with  \(\widehat T_{M\to S}>0\) and \(\widehat
T_{S\to M}<0\). \rev{This feedback links mesoscale organization and turbulent convection.} What makes it distinctly different is that (1)
\(\widehat T_{M\to S}>0\): the mesoscale window makes the turbulence window more chaotic, i.e., the organized squall line structure facilitates the production of turbulence;
(2) \(\widehat T_{S\to M}<0\): the turbulence window makes the mesoscale window more certain and robust, i.e., out of the turbulent convections coherent structures such as the squall line emerges. \rev{This bidirectional feedback may therefore help sustain the organized convection and the rapid evolution of the squall line.}
As the system enters its decay stage,
\(\widehat T_{S\to M}\) becomes positive. \rev{The negative bottom-up contribution to the mesoscale window therefore ceases, and the mature-phase opposite-sign mesoscale--convective feedback pattern disappears.} This finding, albeit based on one particular case,  is very promising in helping understand the intrinsic dynamics
lying deep in the atmosphere as destructive hazardous weather systems take place.

%% file: sections/conclusions.tex
\section{Conclusions}
\label{sec:conclusions}

During the past decades, a quantitative causality analysis has been established from first principles; that is the information flow analysis, as shown in \cite{Liang2016}.
The formalism, however, is with finite dimensional systems. This study generalizes it to the setting of an infinite dimensional Hilbert space.

The generalization, however, is by no means an easy task. As mentioned in the introduction, it
is faced with three obstacles. (1) The first analytical obstacle is the lack of a Lebesgue measure on an infinite dimensional space. (2) If such a measure is provided, as it evolves, its absolute continuity is yet to be proved. (3)
In the direct measure-level derivation, deterministic and stochastic systems need to be dealt with in a unified approach, which is still lacking.

We overcame these obstacles, and developed a measure-theoretic formulation of the information flow in an
infinite-dimensional state space setting. A directional information
flow between selected partial differential equation modes was obtained without requiring an
infinite-dimensional Lebesgue measure. Under the stated Fomin, Sobolev, and
freeze regularity conditions, the original and frozen complement
evolutions admit the density transport needed for entropy differentiation,
and yield the  information flow from subspace $H_{\alpha_j}$ to subspace $H_{\alpha_i}$ as
\[
    T_{\alpha_j\to\alpha_i}(t)
    =
    \int_V
    \mu_{\alpha_j}^{\alpha_i}
    (dv_{\alpha_j};v_{\alpha_i})
    \left[
    \bigl({}^{\excl{v_{\alpha_j}}}\!\mathcal L\bigr)^*
    \mu_{\excl{\alpha_j}}
    \right](dv_{\excl{\alpha_j}};v_{\alpha_j}).
\]
Here
$\alpha_i$ and $\alpha_j$ are disjoint sets of indices,
$\mu$ stands for measure, the backslash "$\backslash$" in the subscripts and superscripts signifies the operator {\em freeze}, and
\({}^{\excl{v_{\alpha_j}}}\)
means freezing the
\(H_{\alpha_j}\)-component before the generator on \(K_{\alpha_j}\), which is complementary to $H_{\alpha_j}$, and its
adjoint are formed.
More details are referred to Theorem~\ref{thm:info_flow_general}.

For linear additive-noise dynamical systems in the form
   $ dX_t=AX_t\,dt+B\,dW_t,$
with a Gaussian measure $\mu_t=\mathcal N(m,\Sigma)$, the above formula reduces to the trace
\[
    T_{\alpha_j\to\alpha_i}
    =
    \operatorname{Tr}\!\left(
        A_{\alpha_i\alpha_j}
        \Sigma_{\alpha_j\alpha_i}
        \Sigma_{\alpha_i\alpha_i}^{-1}
    \right),
\]
where $A_{\alpha_i\alpha_j}$ is an $n_i\times n_j$ matrix (
$n_i$ and $n_j$ are respectively the cardinalities of $\alpha_i$ and $\alpha_j$), and so is the sub-covariance matrix
$\Sigma_{\alpha_i\alpha_j}$.

It has been established that the above formulas are independent of reference measure. This is a very important property, implying that the information flow thus obtained may be intrinsic in nature. One may therefore select at each initial time the reference measure solely for analytical convenience, just as the product measure as selected in the density representation (cf. Corollary~\ref{cor:info_flow_observable}).

The above theory has been applied to investigating the multiscale interaction within the atmosphere, a natural infinite dimensional system, during a squall line event. Squall lines are rapidly evolving mesoscale convective systems that rank among the most destructive weather hazards. How large-scale background flow, the mesoscale system, and the small-scale turbulent convection interact to form such a devastating process is still mostly unknown. In this study, we examined the March 2018 squall line over southern China, for which a highly resolved dataset is available. While some previously identified processes are reconfirmed, a conspicuous new finding is reached. That is, during the mesoscale-small scale interaction, the two scale windows (squall line and turbulence convection) are mutually causal,
but the bottom-up causality, i.e., the information flow from the turbulence scale window to the mesoscale window  \(\widehat T_{S\to M}\) reverses its sign across the shock-like squall line, while its counterpart in the opposite direction, \(\widehat T_{M\to S}\), keeps unchanged. Specifically, at the leading edge, \(\widehat T_{S\to M}<0\), \(\widehat T_{M\to S}>0\) while at the trailing edge,  \(\widehat T_{S\to M}>0\), \(\widehat T_{M\to S}>0\). \rev{At the leading edge, these opposite signs identify a bidirectional feedback with opposing information transfer effects. At the rear, the opposite-sign feedback pattern disappears, marking an abrupt change in the multiscale interaction across the line.}
This finding adds new value to the existing account of squall line dynamics on its maintenance and decay, and will help develop reliable forecasting systems in order to issue in-advance warning prior to the occurrence of such destructive hazards.

\subsection*{Author Contributions}

Kewei Huang and X.~San Liang contributed equally to this work. Both authors read and approved the final paper.

\subsection*{Acknowledgments}

This study was supported by National Science Foundation of China (Grant \#42230105), by Southern Marine Science and Engineering Guangdong Laboratory (Zhuhai) (\#SML2023SP203, \#313022003, \#313022005), and by Shanghai Institute of Mathematics and Interdisciplinary Sciences (\#SIMIS-ID-2025-CA).

\subsection*{Conflicts of Interest}

The authors declare no conflicts of interest.

\subsection*{Data Availability}

The squall-line dataset is available at \url{https://doi.org/10.5281/zenodo.18446978}.

%% file: sections/symbols.tex
\appendix 

\section{Glossary of symbols}
\begin{revblock}
\begin{description}[leftmargin=7.5em,labelwidth=7em,labelsep=0.5em,itemsep=1pt,align=right]
    \item[{\(V,H,V^*\)}] State space, space of admissible directions, and dual of \(V\).
    \item[{\(j_H,j_H^*\)}] Inclusion \(H\hookrightarrow V\) and its adjoint \(V^*\hookrightarrow H\).
    \item[{\(X_t,\mu_t\)}] State process and its distribution at time \(t\).
    \item[{\(\nu\)}] Reference probability measure for density representations.
    \item[{\(\beta_h^\nu\)}] Fomin logarithmic derivative of \(\nu\) along \(h\).
    \item[{\(\mathcal FC_b^\infty(V)\)}] Smooth bounded cylindrical test functions on \(V\).
    \item[{\(D_hF,DF,D^2F\)}] Directional, first, and second derivatives of an observable \(F\).
    \item[{\(\delta_\zeta\)}] Divergence operator with respect to a measure \(\zeta\).

    \item[{\(A,B,W\)}] Drift map, diffusion coefficient, and cylindrical Wiener process.
    \item[{\(Q=BB^*\)}] Diffusion covariance operator.
    \item[{\(\mathcal L,\widehat{\mathcal L\mkern-0mu}\)}] Deterministic drift generator and stochastic Kolmogorov generator.

    \item[{\(H_{\alpha_i},\pi_{\alpha_i}\)}] Finite-dimensional target subspace and its associated projection.
    \item[{\(K_{\alpha_j},H_{\excl{\alpha_j}},\pi_{\excl{\alpha_j}}\)}] Complementary state space, its directional subspace, and the complementary projection.
    \item[{\(\mu_\alpha,\nu_\alpha,\rho_\alpha\)}] Marginal measure, projected reference measure, and marginal density.
    \item[{\(\mu_{\alpha_j}^{\alpha_i},\rho_{\alpha_j\mid\alpha_i}\)}] Conditional source measure and density given the target state.
    \item[{\({}^{\excl{v_{\alpha_j}}}\)}] Freeze operation fixing the source component at \(v_{\alpha_j}\) in the dynamics.
    \item[{\(\widetilde\mu,\widetilde\rho\)}] Measures and densities generated by the freeze comparison evolution.
    \item[{\(S_{\alpha_i},\widetilde S_{\alpha_i}\)}] Target entropy and freeze comparison pseudo-entropy.
    \item[{\(T_{\alpha_j\to\alpha_i}\)}] Information flow from \(H_{\alpha_j}\) to \(H_{\alpha_i}\).
    \item[{\(T^{(A)},T^{(B)}\)}] Drift and diffusion contributions to information flow.
\end{description}
\end{revblock}